\documentclass[11pt,a4paper,reqno]{amsart}
\usepackage[english]{babel}
\usepackage[T1]{fontenc}
\usepackage{verbatim}
\usepackage[shortlabels]{enumitem}
\usepackage{palatino}
\usepackage{amsmath}
\usepackage{mathabx}
\usepackage{amssymb}
\usepackage{amsthm}
\usepackage{amsfonts}
\usepackage{graphicx}
\usepackage{esint}
\usepackage{color}
\usepackage{mathtools}
\usepackage{overpic}
\DeclarePairedDelimiter\ceil{\lceil}{\rceil}

\usepackage[colorlinks = true, citecolor = black]{hyperref}
\author{Tuomas Orponen}
\title{Introduction to splitting dimension}
\address{Department of Mathematics and Statistics\\ University of Jyv\"askyl\"a,
P.O. Box 35 (MaD)\\
FI-40014 University of Jyv\"askyl\"a\\
Finland}
\email{tuomas.t.orponen@jyu.fi}
\date{\today}
\thanks{T.O. is supported by the European Research Council (ERC) under the European Union’s Horizon Europe research and innovation programme (grant agreement No 101087499).}

\newcommand{\R}{\mathbb{R}}

\newcommand{\N}{\mathbb{N}}
\newcommand{\Q}{\mathbb{Q}}

\newcommand{\Z}{\mathbb{Z}}

\newcommand{\spt}{\operatorname{spt}}
\newcommand{\Hd}{\dim_{\mathrm{H}}}

\newcommand{\diam}{\operatorname{diam}}

\newcommand{\dist}{\operatorname{dist}}

\newcommand{\Sd}{\dim_{\mathrm{S}}}

\newcommand{\s}{\mathfrak{s}}

\def\Barint_#1{\mathchoice
          {\mathop{\vrule width 6pt height 3 pt depth -2.5pt
                  \kern -8pt \intop}\nolimits_{#1}}%
          {\mathop{\vrule width 5pt height 3 pt depth -2.6pt
                  \kern -6pt \intop}\nolimits_{#1}}%
          {\mathop{\vrule width 5pt height 3 pt depth -2.6pt
                  \kern -6pt \intop}\nolimits_{#1}}%
          {\mathop{\vrule width 5pt height 3 pt depth -2.6pt
                  \kern -6pt \intop}\nolimits_{#1}}}

\numberwithin{equation}{section}

\theoremstyle{plain}
\newtheorem{thm}[equation]{Theorem}
\newtheorem{"thm"}[equation]{"Theorem"}

\newtheorem{lemma}[equation]{Lemma}
\newtheorem{"lemma"}[equation]{"Lemma"}

\newtheorem{cor}[equation]{Corollary}
\newtheorem{"proposition"}[equation]{"Proposition"}
\newtheorem{proposition}[equation]{Proposition}

\newtheorem{claim}[equation]{Claim}

\theoremstyle{definition}

\newtheorem{definition}[equation]{Definition}

\newtheorem{notation}[equation]{Notation}

\theoremstyle{remark}
\newtheorem{remark}[equation]{Remark}

\newcommand{\nref}[1]{(\hyperref[#1]{#1})}

\DeclareMathSymbol{\intop}  {\mathop}{mathx}{"B3}

\begin{document}

\begin{abstract} This paper introduces the notion of \emph{splitting dimension} $\dim_{\mathrm{S}} K$ for sets $K \subset \R^{d}$. The splitting dimension is a number in $[0,1]$. It is not based on metric covering numbers like many other dimensions in fractal geometry, but rather \emph{splitting numbers}. They measure how often there are "splits" in natural dyadic trees associated to $K$. 

Despite its unconventional definition, the splitting dimension has clean connections to several previous notions of size and dimension. Here are examples:
\begin{itemize}
\item If $\Hd K \geq s > 0$ and $\dim_{\mathrm{A}} K \leq t$, then $\dim_{\mathrm{S}} K \geq s/t$.
\item If $K$ is compact and uniformly perfect, then $\Sd K = 1$. 
\end{itemize}
Both points imply that compact Ahlfors $s$-regular sets with $s > 0$ have maximal splitting dimension. 

Hausdorff dimension can be characterised by $s$-Frostman measures. In analogy, splitting dimension will be characterised by \emph{$s$-splitting measures}.

The paper also develops a theory of \emph{splitting uniform sets}. These are a natural counterpart of \emph{uniform sets}, but defined via splitting numbers instead of dyadic covering numbers.

  \end{abstract}

\maketitle

\tableofcontents

\section{Introduction}\label{s:introduction}

The purpose of this paper is to introduce the \emph{splitting dimension} of a set $K \subset \R^{d}$, denoted $\Sd K$. This paper is only intended as a "handbook" for the new notion, and possible applications will be studied elsewhere.

To quickly grasp the idea behind the splitting dimension, think of a non-uniform infinite tree $\mathcal{T}$, where every vertex has between $1$ and $b$ children, for some $b \geq 2$. Consider a vertex $v$ at depth $n$. Count the number of "splitting" ancestors of $v$ with $\geq 2$ children. If this number is typically $\geq n(s - o_{n \to \infty}(1))$, we would like to say that $\mathcal{T}$ has splitting dimension $\geq s$. The word "typically" is intentionally vague.

A number of questions arise from this heuristic discussion:
\begin{itemize}
\item Does the notion deserve to be called a dimension?
\item How to meaningfully define the notion for sets $K \subset \R^{d}$? 
\item How does $\Sd K$ compare to classical notions of dimension?
\end{itemize}
We next write a few words about the definition of splitting dimension for sets $K \subset \R^{d}$. A difficulty in finding a good notion is that there is no single canonical tree associated with $K$. The tree of dyadic cubes intersecting $K$, denoted $\mathcal{D}(K)$, is still a fair starting point. 

Consider the standard $\tfrac{1}{2}$-dimensional Cantor set $K \subset [0,1)$, generated by the intervals $[0,\tfrac{1}{4}]$ and $[\tfrac{3}{4},1]$, but remove all right end-points of dyadic intervals from $K$. Now the tree $\mathcal{D}(K)$ has a structure where vertices of even generations have $2$ children (the root $[0,1)$ has generation $0$), and vertices of odd generations have one child. If we followed our initial tree-based idea of defining splitting dimension, we should declare $\Sd K := \tfrac{1}{2}$.

However, we get a different answer if we replace the tree $\mathcal{D}(K)$ of dyadic intervals by the tree $\mathcal{D}^{2}(K)$ of $4$-adic intervals. In this tree every vertex has $2$ children, so we should instead declare that $\Sd K := 1$.

The actual definition proposed in the paper gives $\Sd K = 1$. For highly uniform sets $K$ such as the Cantor set above, the splitting dimension could be obtained by considering all $2^{-T}$-adic trees $\mathcal{D}^{T}(K)$, and taking the supremum of their tree-based dimensions.

How should the definition be posed if $K$ is not as uniform as the Cantor set? For a general set $K$, regardless of dyadic tree, the "number of splitting ancestors", and their proportion, may vary from point to point. The "proportion of splitting ancestors" may not even be well-defined.

To get around this issue, the actual definition of $\Sd K$ is posed rather differently, mimicking the definition of Hausdorff dimension. The main idea is to consider countable (fractional) covers of $K$ by sets which have a controlled \emph{maximal splitting number} (Definition \ref{def:pointwiseSplitting}) relative to the grid $\mathcal{D}^{T}(\R^{d})$. This idea of using countable covers leads first to an \emph{$s$-dimensional splitting content} (Definition \ref{def:splittingContent}), and eventually to the notion of splitting dimension (Definition \ref{def:splittingDimension}).

Does the ensuing splitting dimension $\Sd K$ depend on the choice of the dyadic grid? In the discussion above, $\mathcal{D}^{T}(K)$ still consisted of standard dyadic cubes, we just compressed $T$ generations into a single generation. It turns out that $\Sd K$ is translation-invariant: $\Sd (K + x) = \Sd K$ for all $x \in \R^{d}$ (corollary of Theorem \ref{thm2}). Consequently, the splitting dimension defined relative to translated grids $\{x + Q : Q \in \mathcal{D}^{T}(\R^{d})\}$, $T \geq 1$ (for $x \in \R^{d}$ fixed) would have the same value as our current definition.

\subsection{Outline of the paper} The definition of splitting dimension is given in Section \ref{s:mainDefinitions}. Here is a list of some of its main properties, and where in the paper they will be proven:

\begin{itemize}
\item If $\Sd K > 0$, then $\Hd K > 0$ (Remark \ref{rem7}).
\item If $\Hd K \geq s > 0$ and $\dim_{\mathrm{A}} K \leq t$, then $\Sd K \geq s/t$ (Proposition \ref{prop18}). In particular, Ahlfors $s$-regular sets have full splitting dimension for $s > 0$.
\item Every compact uniformly perfect set has full splitting dimension (Theorem \ref{thm1}). Compactness is necessary, because e.g. $\Sd \mathbb{Q}^{d} = 0$.
\item Splitting dimension is bi-Lipschitz invariant, and more generally invariant under "snowflake embeddings" (Theorem \ref{thm2}).

\item There is a notion of \emph{$s$-splitting measures} (Section \ref{s:sSplitting}) which characterise the splitting dimension of compact sets. The support of an $s$-splitting measure has splitting dimension $\geq s$ (Lemma \ref{lemma5}). Conversely, every compact set $K \subset [0,1)^{d}$ with $\Sd K > s$ supports an $s$-splitting probability measure (Theorem \ref{lemma:Frostman}).

\item There is a natural notion of \emph{splitting uniform sets} (Definition \ref{def:splittingUniformSet}), and an associated \emph{splitting function} $f \colon [0,m] \to [0,m]$ (Definition \ref{def:splittingFunction}). It encodes the splitting behaviour of a splitting uniform set across different scales (Proposition \ref{prop10}). 
\end{itemize}

\subsection*{Acknowledgements} Part of this work was carried out at the Institut Mittag-Leffler in Djursholm, Sweden, with the support from the Swedish Research Council (grant no. 2021-06594). I thank the administrative staff -- Anna Bohe, Sofie Upmark, Cristian Wahl\'en, and Maja Widerberg -- and the institute management -- Hans Ringstr\"om and Georgios Dimitroglou Rizell -- for pleasant and efficient collaboration during the semester.

\subsection*{AI declaration} The main definitions and statements are due to the author, but ChatGPT 6.1 Sol and 6.2 Sol helped find the most elegant proofs of many of the included results. Some of GPT's main insights were (a) the efficient use of the \emph{obvious measure} (Definition \ref{def:obviousMeasure}) wherever it appears, (b) the linear programming proof of the $\delta$-discretised version of "Frostman's lemma" for $s$-splitting measures (Proposition \ref{prop16}), (c) the decomposition result in Lemma \ref{lemma3} which allows one to control the splitting number of dyadic neighbourhoods, (d) the definition of $\mathrm{rank}(\mathbf{Q})$ in the proof of Lemma \ref{lemma8}, and (e) the use of \emph{weighted splitting numbers} in the proof of Proposition \ref{prop6}.

All the text in the paper is human-written, but GPT assisted in spotting mistakes. The author takes credit for all remaining errors.

\section{Splitting content and dimension}\label{s:mainDefinitions}

\subsection{Dyadic notation and pointwise splitting numbers}\label{s:splittingNumbers}

\begin{notation}[Dyadic cubes and related notation] Let $\delta \in 2^{-\Z}$. The notation $\mathcal{D}_{\delta}(\R^{d})$ stands for the dyadic cubes in $\R^{d}$ of side-length $\delta$. For $A \subset \R^{d}$, we write $\mathcal{D}_{\delta}(A) := \{Q \in \mathcal{D}_{\delta}(\R^{d}) : A \cap Q \neq \emptyset\}$, and
\begin{displaymath} |A|_{\delta} := |\mathcal{D}_{\delta}(A)|. \end{displaymath}
We abbreviate $\mathcal{D}_{\delta} := \mathcal{D}_{\delta}([0,1)^{d})$. For a measure $\mu$ on $\R^{d}$, we will write
 \begin{displaymath} \mathcal{D}_{2^{-n}}(\mu) := \{Q \in \mathcal{D}_{2^{-n}}(\R^{d}) : \mu(Q) > 0\}, \qquad n \in \Z. \end{displaymath}
 For $x \in \R^{d}$ and $n \in \Z$, we write $Q_{n}(x)$ for the unique element of $\mathcal{D}_{2^{-n}}(\R^{d})$ containing $x$.   \end{notation}
 The next definition counts "how many splitting scales" there are in the tree of $2^{-T}$-adic cubes above a point $x \in P$.
\begin{definition}[Pointwise splitting number]\label{def:pointwiseSplitting} Fix an integer $T \geq 1$, and let $P \subset \R^{d}$. For $x \in \R^{d}$ and $\delta = 2^{-nT}$ with $n \in \Z$, set
\begin{equation}\label{form15} \s_{2^{-T}}(P,x \mid \delta) := |\{j \in \Z \cap (-\infty,n] : |\mathcal{D}_{2^{-jT}}(P \cap Q_{(j - 1)T}(x))| \geq 2\}|. \end{equation}
Typically the scale $2^{-T}$ will be clear from context, and we abbreviate 
\begin{displaymath} \s_{2^{-T}}(P,x \mid \delta) =: \s(P,x \mid \delta). \end{displaymath}
It will also be convenient to introduce the \emph{maximal splitting number}
\begin{displaymath} \|P\|_{\infty,\delta} := \|P\|^{2^{-T}}_{\infty,\delta} := \sup \{\s_{2^{-T}}(P,x \mid \delta) : x \in P\}, \qquad \emptyset \neq P \subset \R^{d}. \end{displaymath} 
We also define $\|\emptyset\|_{\infty,\delta} := 0$.
\end{definition}

\begin{notation}\label{not1} Let $s \geq 0$, $T \geq 1$, and $n \in \Z$. For $P \subset \R^{d}$, write
\begin{displaymath} \rho(P,n,s,T) := \rho(P,n,s) := 2^{\|P\|_{\infty,2^{-nT}} - sn}. \end{displaymath} 
\end{notation} 

We record the following rescaling invariance.
\begin{lemma}\label{lemma9} Let $n_{0} \in \Z$, $T \geq 1$, and $s \geq 0$. Let $Q \in \mathcal{D}_{2^{-n_{0}T}}(\R^{d})$, and let $S_{Q} \colon \R^{d} \to \R^{d}$ be the rescaling map which takes $Q$ to $[0,1)^{d}$. Then,
\begin{displaymath} \rho(S_{Q}(P),n - n_{0},s) = 2^{sn_{0}} \cdot \rho(P,n,s), \qquad P \subset Q.  \end{displaymath}
\end{lemma}

\begin{proof} Fix $x \in P$ and $n \in \Z$. Then 
\begin{displaymath} \s_{2^{-T}}(S_{Q}(P),S_{Q}(x) \mid 2^{-(n - n_{0})T}) = \s_{2^{-T}}(P,x \mid 2^{-nT}), \qquad x \in P. \end{displaymath}
Therefore $\|S_{Q}(P)\|_{\infty,2^{-(n - n_{0})T}} = \|P\|_{\infty,2^{-nT}}$, and finally
\begin{align*} \rho(S_{Q}(P),n - n_{0},s) & = 2^{\|S_{Q}(P)\|_{\infty,2^{-(n - n_{0})T}} - s(n - n_{0})}\\
& = 2^{sn_{0}} \cdot 2^{\|P\|_{\infty,2^{-nT}} - sn} = 2^{sn_{0}} \cdot \rho(P,n,s), \end{align*}
as claimed.  \end{proof} 

\subsection{Splitting content and dimension}\label{s:splittingDimension} We pose the main definitions in the paper.

\begin{definition}[$s$-splitting content]\label{def:splittingContent} Let $T \geq 1$, $s \geq 0$, $n \in \Z$, and write $\delta := 2^{-nT}$. For $K \subset \R^{d}$, we recall Notation \ref{not1}, and write
\begin{displaymath} \mathcal{S}^{s}_{\delta,\infty}(K) := \mathcal{S}^{s,T}_{\delta,\infty}(K) := \inf \left\{ \sum_{j = 1}^{\infty} a_{j} \rho(P_{j},n_{j},s) : \sum_{j = 1}^{\infty} a_{j}\mathbf{1}_{P_{j}} 
\geq \mathbf{1}_{K}\right\}. \end{displaymath} 
The "$\inf$" runs over families $\{P_{j}\}_{j \geq 1}$ of subsets of $\R^{d}$, over all sequences $\{a_{j}\}_{j \geq 1}$ of non-negative reals, and over all sequences $\{n_{j}\}_{j \geq 1}$ of integers with $n_{j} \leq n$.

We also define $\mathcal{S}^{s}_{\infty}(K)$ as above, except removing the restriction $n_{j} \leq n$.
\end{definition}

\begin{remark}\label{rem5} Since $\rho(P,n,s)$ only depends on $\cup \mathcal{D}_{2^{-nT}}(P)$, we could equivalently in Definition \ref{def:splittingContent} assume that $P_{j} = \cup \mathcal{P}_{j}$ for some $\mathcal{P}_{j} \subset \mathcal{D}_{2^{-n_{j}T}}(\R^{d})$ (with $n_{j} \leq n$). \end{remark} 

\begin{remark}\label{rem6} It is easy to check that the splitting content $\mathcal{S}^{s}_{\delta,\infty}$ is an outer measure for every $s \geq 0$ and $\delta \in 2^{-T\Z}$. It also enjoys the following rescaling invariance. Let $Q \in \mathcal{D}_{2^{-nT}}(\R^{d})$ for some $n \in \Z$, and let $S_{Q}$ be the homothety which takes $Q$ to $[0,1)^{d}$. Then,
\begin{equation}\label{rescalingIdentity} \mathcal{S}^{s}_{2^{nT}\delta,\infty}(S_{Q}(K)) = 2^{sn} \cdot \mathcal{S}^{s}_{\delta,\infty}(K), \qquad K \subset Q. \end{equation} 
This follows easily from Lemma \ref{lemma9}. Here is another easy property: for $T \geq 1$ and $Q \in \mathcal{D}_{2^{-nT}}(\R^{d})$, it holds
\begin{displaymath} \mathcal{S}^{s,T}_{\infty}(Q) \leq \rho(Q,n,s) = 2^{-ns} = \ell(Q)^{s/T}, \end{displaymath}
where $\ell(Q)$ is the side-length of $Q$. This yields $\mathcal{H}_{\infty}^{s/T}(K) \gtrsim_{d} \mathcal{S}^{s,T}_{\infty}(K)$ for all $K \subset \R^{d}$, where $\mathcal{H}^{t}_{\infty}$ is the $t$-dimensional Hausdorff content, see \cite[Section 4.3]{zbMATH01249699}.
\end{remark}

The notion of $s$-splitting content finally allows us to define the splitting dimension:

\begin{definition}[Splitting dimension]\label{def:splittingDimension} Define $\Sd \emptyset := 0$. For $\emptyset \neq K \subset \R^{d}$, define
\begin{displaymath} \Sd K := \sup \{s \geq 0 : \text{there exists $T \geq 1$ such that } \mathcal{S}^{s,T}_{\infty}(K) > 0\}, \end{displaymath}
\end{definition}

\begin{remark} If $K \neq \emptyset$, then $\mathcal{S}^{0,T}_{\infty}(K) \geq 1$ for all $T \geq 1$. This follows easily from the fact that $\rho(P,n,0) \geq 1$ for every set $P \subset \R^{d}$ and every $n \in \Z$. \end{remark}

\begin{remark}\label{rem7} If $\Sd K > 0$, then $\mathcal{S}^{s,T}_{\infty}(K) > 0$ for some $s > 0$ and $T \geq 1$. Then the comparison with Hausdorff content in Remark \ref{rem6} shows that $\Hd K \geq s/T > 0$. \end{remark}

\begin{remark} Splitting dimension could be defined relative to some translated dyadic grid $\{Q + x : Q \in \mathcal{D}(\R^{d})\}$, and its value would not change. This is because splitting dimension is translation invariant (a special case of Theorem \ref{thm2}). \end{remark}

\subsection{Comparison with other notions of dimension and size}\label{s:comparison} In this section we compare splitting dimension with Hausdorff and Assouad dimension (Definition \ref{def:assouadDimension}).

\begin{proposition}\label{prop17} Let $0 \leq s \leq d$ and $K \subset \R^{d}$ with $\diam(K) \in (0,\infty)$. Then, for every $T \in \N$,
\begin{displaymath} \mathcal{S}^{s/d,T}_{\infty}(K) \gtrsim_{d,T} \diam(K)^{s/(dT) - s} \cdot \mathcal{H}^{s}_{\infty}(K). \end{displaymath} 
In particular, $\Sd K \geq \tfrac{1}{d} \Hd K$. \end{proposition} 

For the proof, we introduce the following useful concept:

\begin{definition}[Obvious measure]\label{def:obviousMeasure} Fix $T \geq 1$. Let $P \subset [0,1)^{d}$ be a finite non-empty union of dyadic cubes (of possibly different generations). We define a probability measure $\nu_{P}$ on $P$ (with $\spt \nu_{P}$ equal to the closure of $P$), which will be called the \emph{obvious measure on $P$}.

Let $\nu_{0}$ be Lebesgue measure on $[0,1)^{d}$. Assume then that, for some $j \geq 0$, the measure $\nu_{j}$ has already been defined. We assume inductively that $\nu_{j}$ is a weighted sum of Lebesgue measures on cubes $\mathbf{Q} \in \mathcal{D}_{2^{-jT}}$. 

To define $\nu_{j + 1}$, fix $\mathbf{Q} \in \mathcal{D}_{2^{-jT}}(P)$, and write 
\begin{equation}\label{form21} N_{P}(\mathbf{Q}) := |\mathcal{D}_{2^{-(j + 1)T}}(P \cap \mathbf{Q})|. \end{equation}
Define $\nu_{j + 1}$ by splitting the $\nu_{j}$-mass of $\mathbf{Q}$ equally among its $2^{-T}$-adic children intersecting $P$. Formally,
\begin{displaymath} \nu_{j + 1} := \sum_{\mathbf{Q} \in \mathcal{D}_{2^{-jT}}(P)} \frac{\nu_{j}(\mathbf{Q})}{N_{P}(\mathbf{Q})} \sum_{Q \in \mathcal{D}_{2^{-(j + 1)T}}(P \cap \mathbf{Q})} \frac{\mathcal{L}^{d}|_{Q}}{\mathcal{L}^{d}(Q)}.  \end{displaymath}
Since $P$ is a finite union of dyadic cubes, there exists an index $j_{0} \in \N$ such that $\nu_{j} = \nu_{j_{0}}$ for all $j \geq j_{0}$. We now set $\nu_{P} := \nu_{j_{0}}$.

A more accurate notation would be $\nu_{P}^{T}$, but $T$ will always be clear from context.
\end{definition} 

The following identity is clear from the definition of the obvious measure:

\begin{proposition}\label{prop7} Let $\emptyset \neq P \subset [0,1)^{d}$ be a finite union of dyadic cubes. Let $\nu_{P}$ be the obvious measure on $P$. Then,
\begin{equation}\label{form22} \nu_{P}(p) = \prod_{j = 0}^{n - 1} \frac{1}{N_{P}(Q_{jT}(p))}, \qquad p \in \mathcal{D}_{2^{-nT}}(P), \, n \geq 1. \end{equation} 
Here $Q_{jT}(p) \in \mathcal{D}_{2^{-jT}}$ is the unique element of $\mathcal{D}_{2^{-jT}}$ containing $p$, and $N_{P}(Q_{jT}(p))$ is the quantity from \eqref{form21} with $\mathbf{Q} := Q_{jT}(p)$. \end{proposition}

We will also need the following "weighted sub-additivity" for Hausdorff content. For a proof (even in metric spaces), see \cite[Theorem 3.13]{MR4307012}.
\begin{lemma}\label{lemma4} For every $d \in \N$ and $s \in [0,d]$ there exists a constant $c_{s} > 0$ such that the following holds. Let $K \subset \R^{d}$, let $\{P_{j}\}_{j \in \N}$ be a family of subsets of $\R^{d}$, and let $\{a_{j}\}_{j \in \N}$ be a sequence of non-negative real numbers such that
\begin{displaymath} \sum_{j \in \N} a_{j}\mathbf{1}_{P_{j}} \geq \mathbf{1}_{K}. \end{displaymath}
Then, $\sum_{j} a_{j}\mathcal{H}^{s}_{\infty}(P_{j}) \geq c_{s}\mathcal{H}^{s}_{\infty}(K)$. Moreover, $\inf_{s \in [0,d]} c_{s} > 0$.
\end{lemma}

We are then equipped to prove Proposition \ref{prop17}.

\begin{proof}[Proof of Proposition \ref{prop17}] We may assume that $K \subset Q_{0}$ for some cube $Q_{0} \in \mathcal{D}_{2^{-nT}}(\R^{d})$, where $2^{-nT} \sim \diam(K)$ Otherwise, first choose a subset $K' \subset K$ with the previous property, satisfying $\mathcal{H}^{s}_{\infty}(K') \gtrsim_{d} \mathcal{H}^{s}_{\infty}(K)$. Second, we may assume that $Q_{0} = [0,1)^{d}$. Indeed, if this case has already been established, the general case follows by applying the special case to $S_{Q}(K)$, and using the rescaling identity \eqref{rescalingIdentity}:
\begin{displaymath} \mathcal{S}^{s/d,T}_{\infty}(K) = 2^{-sn/d} \mathcal{S}^{s/d,T}_{\infty}(S_{Q}(K)) \gtrsim 2^{-sn/d} \cdot \mathcal{H}^{s}_{\infty}(S_{Q}(K)) = 2^{snT - sn/d} \cdot \mathcal{H}^{s}_{\infty}(K).  \end{displaymath} 
Here $2^{snT - sn/d} = (2^{-nT})^{s/(dT) - s} \sim_{d,T} \diam(K)^{s/(dT) - s}$.

We then assume that $K \subset [0,1)^{d}$. Let $\{a_{j}\}_{j \geq 1} \subset [0,\infty)$, and let $\{P_{j}\}_{j \geq 1}$ be a family of sets such that $\sum_{j} a_{j}\mathbf{1}_{P_{j}} \geq \mathbf{1}_{K}$. Let also $\{n_{j}\}_{j \geq 1}$ be a sequence of natural numbers. We need to show that
\begin{equation}\label{form40} \sum_{j} a_{j}\rho(P_{j},n_{j},s/d) \gtrsim_{d} \mathcal{H}^{s}_{\infty}(K). \end{equation}  
As already pointed out in Remark \ref{rem5}, we may assume that $P_{j} = \cup \mathcal{P}_{j}$ for some family $\mathcal{P}_{j} \subset \mathcal{D}_{2^{-n_{j}T}}(\R^{d})$. Additionally, the assumption $K \subset [0,1)^{d}$ allows us to assume that also $P_{j} \subset [0,1)^{d}$ (otherwise replace $P_{j}$ by $P_{j} \cap [0,1)^{d}$). Abbreviate $\delta_{j} := 2^{-n_{j}T}$. We start by noting that
 \begin{equation}\label{form9a} |\mathcal{P}_{j}| \leq 2^{dT\|P_{j}\|_{\infty,\delta_{j}}}, \qquad j \in \N. \end{equation}
 To see this, let $\nu_{j}$ be the obvious measure on $P_{j}$, and observe that 
 \begin{equation}\label{form46} \nu_{j}(p) \geq 2^{-dT\|P_{j}\|_{\infty,\delta_{j}}}, \qquad p \in \mathcal{P}_{j}. \end{equation}
This follows from \eqref{form22}, since $N_{P_{j}}(Q_{iT}(p)) \leq 2^{dT}$ for all $0 \leq i \leq n_{j} - 1$, and there are at most $\|P_{j}\|_{\infty,\delta_{j}}$ many indices $i \in \{0,\ldots,n_{j} - 1\}$ such that $N_{P_{j}}(Q_{iT}(p)) > 1$. The uniform lower bound \eqref{form46} yields $1 = \sum_{p} \nu_{j}(p) \geq |\mathcal{P}_{j}|2^{-dT\|P_{j}\|_{\infty,\delta}}$, as claimed in \eqref{form9a}.
 
 To proceed with the proof of \eqref{form40}, we may now use the upper bound \eqref{form9a} to conclude that
 \begin{displaymath} \mathcal{H}^{s}_{\infty}(P_{j}) \lesssim_{d} 2^{dT\|P_{j}\|_{\infty,\delta_{j}} - sn_{j}T} = 2^{dT(\|P_{j}\|_{\infty,\delta_{j}} - (s/d)n_{j})}, \qquad j \in \N. \end{displaymath} 
 Clearly also $\mathcal{H}^{s}_{\infty}(P_{j}) \lesssim_{d} 1$, so $\mathcal{H}^{s}_{\infty}(P_{j}) \lesssim \rho(P_{j},n_{j},s/d)$. Therefore,
 \begin{displaymath} \sum_{j} a_{j}\rho(P_{j},n_{j},s/d) \gtrsim_{d} \sum_{j} a_{j}\mathcal{H}^{s}_{\infty}(P_{j}) \gtrsim_{s} \mathcal{H}^{s}_{\infty}(K), \end{displaymath}
 using Lemma \ref{lemma4} in the final inequality. This completes the proof of the proposition. \end{proof}
 
 A refined version of the argument gives Proposition \ref{prop18} below, which allows one to increase the exponent $s/d$, provided that there is a non-trivial upper bound on the Assouad dimension $\dim_{\mathrm{A}} K$. (We only prove this for $K \subset [0,1)^{d}$, but a rescaling trick as in the proof of Proposition \ref{prop17} would yield a version for $K \subset \R^{d}$.) Let us first recap the definition of Assouad dimension:
 \begin{definition}[Assouad dimension]\label{def:assouadDimension} Let $K \subset \R^{d}$. The \emph{Assouad dimension of $K$}, denoted $\dim_{\mathrm{A}} K$, is defined as
 \begin{displaymath} \dim_{\mathrm{A}} K := \inf\{s \geq 0 : \exists \, C > 0 \text{ s.t. } |K \cap Q|_{r} \leq C(R/r)^{s} \text{ for all } r \leq R \text{ and } Q \in \mathcal{D}_{R}(\R^{d})\}. \end{displaymath}
 (Here $r,R \in 2^{-\Z}$.) For $s > \dim_{\mathrm{A}} K$, let $C_{\mathrm{A}}(K,s) > 0$ be the least constant such that the inequality $|K \cap Q|_{r} \leq C(R/r)^{s}$ holds for all $r \leq R$ and $Q \in \mathcal{D}_{R}(\R^{d})$.
 \end{definition} 
 
 \begin{proposition}\label{prop18} Let $0 \leq s \leq t \leq d$, and let $K \subset [0,1)^{d}$ be a set with $\dim_{\mathrm{A}} K \leq t$. Then, for every $\tau > t$, there exists $T \geq 1$ (depending on $t,\tau$, and the constant $C_{\mathrm{A}}(K,(t + \tau)/2)$) such that
 \begin{displaymath} \mathcal{S}^{s/\tau,T}_{\infty}(K) \gtrsim_{d} \mathcal{H}^{s}_{\infty}(K). \end{displaymath} 
 In particular, $\Sd K \geq \tfrac{1}{t} \Hd K$ (with the interpretation $\tfrac{1}{t} \Hd K = 0$ if $\Hd K = 0$).
 \end{proposition}
 
 \begin{remark} The qualitative conclusion $\Sd K \geq \tfrac{1}{t} \Hd K$ holds for all $K \subset \R^{d}$, not only for subsets of the unit cube. The cleanest way to confirm this is use the fact that splitting dimension is translation and dilation invariant (Theorem \ref{thm2}).\end{remark} 
 
 \begin{proof}[Proof of Proposition \ref{prop18}] Fix $T \in \N$ and $\tau > t$, thus $(t + \tau)/2 > t$. By the definition of Assouad dimension applied at exponent $(t + \tau)/2$, there exists a constant $C := C_{\mathrm{A}}(K,(t + \tau)/2) > 0$ such that
\begin{displaymath} |K \cap Q|_{2^{-jT}} \leq C2^{T (\tau + t)/2}, \qquad Q \in \mathcal{D}_{2^{-(j - 1)T}}, \, j \geq 1. \end{displaymath}
In particular, taking $T \in \N$ large enough depending on $C$ and $\tau - t$,
\begin{equation}\label{form7b} |K \cap Q|_{2^{-jT}} \leq 2^{\tau T}, \qquad Q \in \mathcal{D}_{2^{-(j - 1)T}}, \, j \geq 1. \end{equation} 
Now, fix $n \in \N$, and let $P \subset [0,1)^{d}$ be a Borel set. If $T \in \N$ is so large that \eqref{form7b} holds,
\begin{equation}\label{form45} |P \cap K|_{2^{-nT}} \leq 2^{\tau T\|P\|_{\infty,2^{-nT}}}. \end{equation}
The proof is the same as the proof of \eqref{form9a}.

Now, we claim that, with the choice of $T$ as above, it holds
\begin{displaymath} \sum_{j} a_{j}\rho(P_{j},n_{j},s/\tau) \gtrsim_{d} \mathcal{H}^{s}_{\infty}(K), \end{displaymath} 
whenever $\{P_{j}\}_{j}$ and $\{a_{j}\}_{j} \subset [0,\infty)$ are such that $\sum_{j} a_{j}\mathbf{1}_{P_{j}} \geq \mathbf{1}_{K}$. 

Indeed, \eqref{form45} allows us to estimate (writing $\delta_{j} := 2^{-n_{j}T}$)
\begin{displaymath} \mathcal{H}^{s}_{\infty}(P_{j} \cap K) \lesssim_{d} 2^{\tau T\|P_{j}\|_{\infty,\delta_{j}} - sn_{j}T} = 2^{\tau T(\|P_{j}\|_{\infty,\delta_{j}} - (s/\tau)n_{j})}, \qquad j \in \N.  \end{displaymath}
In particular, assuming that $T \geq 1/\tau$, we find $\mathcal{H}^{s}_{\infty}(P_{j} \cap K) \lesssim_{d} \rho(P_{j},n_{j},s/\tau)$. The remainder of the argument can be copied from the proof of Proposition \ref{prop17}. \end{proof} 

The following corollary is immediate, because Ahlfors regular sets have equal Hausdorff and Assouad dimension:

\begin{cor} Let $K \subset [0,1)^{d}$ be an Ahlfors $s$-regular set with $s \in (0,d]$. Then $\Sd K = 1$.
\end{cor}

\subsection{More examples} To provide a rich class of natural sets with a lower bound on $\Sd K$, we introduce the following concept:

\begin{definition}[Everywhere $s$-splitting set]\label{def:uniformlySplittingSet} Let $T \geq 1$, and $C,s \geq 0$. A set $P \subset \R^{d}$ is called \emph{everywhere $(s,2^{-T},C)$-splitting} if $P \neq \emptyset$, and 
\begin{displaymath} \s_{2^{-T}}(P,x \mid 2^{-nT}) \geq sn - C, \qquad x \in P, \, n \in \N. \end{displaymath}
A set $P \subset \R^{d}$ is called \emph{everywhere $s$-splitting} if there exist $C \geq 0$ and $T \geq 1$ such that $P$ is everywhere $(s,2^{-T},C)$-splitting.
\end{definition}

\begin{proposition}\label{prop21} Let $K \subset [0,1)^{d}$ be compact and everywhere $s$-splitting. Then $\Sd K \geq s$. \end{proposition} 

Compactness is necessary in Proposition \ref{prop21}, as the example $\Q^{d} \cap [0,1)^{d}$ shows. The proof is postponed to Section \ref{s1}. Finally, we recall the notion of \emph{uniformly perfect sets}:

\begin{definition}[Uniformly perfect set] A set $K \subset \R^{d}$ is called \emph{uniformly perfect} if $\diam(K) > 0$, and there exists $\beta > 0$ such that
\begin{displaymath} K \cap B(x,r) \not\subset B(x,\beta r), \qquad x \in K, \, 0 < r \leq \diam(K). \end{displaymath}
\end{definition}

\begin{thm}\label{thm1} Let $K \subset \R^{d}$ be compact and uniformly perfect. Then $\Sd K = 1$. \end{thm} 

This proof is also postponed to Section \ref{s1}.

\section{Snowflaking invariance}\label{s:snowflakeInvariance} In this section we show that the splitting dimension is invariant under bi-Lipschitz maps, or more generally maps satisfying $|f(x) - f(y)| \sim |x - y|^{\alpha}$ for some $\alpha > 0$ (such maps are sometimes called \emph{snowflake maps}, hence the title of the section).

\begin{thm}\label{thm2} Let $d,D \in \N$, $\alpha > 0$, and $0 < c \leq C < \infty$. Let $K \subset \R^{d}$, and let $f \colon K \to f(K) \subset \R^{D}$ be a map satisfying
\begin{displaymath} c|x - y|^{\alpha} \leq |f(x) - f(y)| \leq C|x - y|^{\alpha}, \qquad x,y \in K. \end{displaymath}
Then $\Sd K = \Sd f(K)$. \end{thm}
 
 To prove Theorem \ref{thm2}, we start by showing that every set $P$ (contained in some unit cube), can be decomposed into a bounded number of pieces $P_{1},\ldots,P_{M}$ such that the splitting numbers of the images $f(P_{i})$ are controlled by the splitting numbers of $P$:

\begin{lemma}\label{lemma10} For every $d,D,T \in \N$, $\alpha > 0$, and $0 < c \leq C < \infty$, there exists $\mathbf{A} = \mathbf{A}(\alpha,c,C,d,D,T) \geq 1$ such that the following holds.

Let $Q_{0} \in \mathcal{D}_{1}(\R^{d})$, $P \subset Q_{0}$, and let $f \colon P \to f(P) \subset \R^{D}$ be a map satisfying 
\begin{displaymath} c|x - y|^{\alpha} \leq |f(x) - f(y)| \leq C|x - y|^{\alpha}, \qquad x,y \in P. \end{displaymath}
Let also $m \in \N \cup \{0\}$ and $\ell,U \in \N$ with $U = \ell T$. Write $\delta = 2^{-mU}$. Then, there exist sets $P_{1},\ldots,P_{M} \subset P$ such that
\begin{displaymath} M \leq \mathbf{A}^{m + 1} \quad \text{and} \quad P \subset \bigcup_{i = 1}^{M} P_{i}, \end{displaymath}
and
\begin{displaymath} \s_{2^{-T}}(f(P_{i}),f(x) \mid 2^{-\ceil{\alpha \ell m}T}) \leq \ceil{\alpha \ell} \cdot \s_{2^{-U}}(P,x \mid \delta), \qquad x \in P_{i}, \, 1 \leq i \leq M. \end{displaymath}
\end{lemma}

\begin{proof} To find the final sets $P_{1},\ldots,P_{M}$, we will construct intermediate families $P_{1}^{j},\ldots,P_{M_{j}}^{j}$, for each $0 \leq j \leq m$. The sets $P_{i}^{j}$ will satisfy natural counterparts of the main conclusions, namely
\begin{equation}\label{form66} M_{j} \leq \mathbf{A}^{j + 1} \quad \text{and} \quad P \subset \bigcup_{i = 1}^{M_{j}} P_{i}^{j}, \end{equation}
and
\begin{equation}\label{form67}  \s_{2^{-T}}(f(P_{i}^{j}),f(x) \mid 2^{-\ceil{\alpha \ell j}T}) \leq \ceil{\alpha \ell} \cdot \s_{2^{-U}}(P,x \mid 2^{-jU}), \quad x \in P_{i}^{j}, \, 1 \leq i \leq M_{j}. \end{equation}
In particular, the sets $P_{1}^{m},\ldots,P_{M_{m}}^{m}$ will satisfy the claims of the lemma. The value of $\mathbf{A}$ will be determined implicitly by geometric considerations at \eqref{form73}. 

We start by constructing the family $P_{1}^{0},\ldots,P_{M_{0}}^{0}$. Recall that $P \subset Q_{0}$. It follows that $f(P)$ is contained in the union of $\mathbf{A}_{0} \lesssim_{\alpha,C,d,D} 1$ many unit cubes, say $Q_{1},\ldots,Q_{\mathbf{A}_{0}} \in \mathcal{D}_{1}(\R^{D})$. We let 
\begin{displaymath} P_{i}^{0} := f^{-1}(f(P) \cap Q_{i}), \qquad 1 \leq i \leq \mathbf{A}_{0}. \end{displaymath}
Evidently \eqref{form67} is satisfied with $M_{0} = \mathbf{A}_{0}$. Moreover, $\ceil{\alpha \ell j} = 0$ for $j = 0$. Since each $f(P_{i}^{j})$ is contained in a single unit cube, it holds
\begin{displaymath} \s_{2^{-T}}(f(P_{i}^{j}),f(x) \mid 1) = 0 = \ceil{\alpha \ell} \cdot \s_{2^{-U}}(P,x \mid 2^{-jU}), \qquad x \in P_{i}^{0}, \, 1 \leq i \leq \mathbf{A}_{0}. \end{displaymath}
This completes the construction in the case $j = 0$.

Assume next that the sets $P_{i}^{j}$, $1 \leq i \leq M_{j}$, have already been constructed for some $0 \leq j \leq m - 1$, and satisfy \eqref{form66}-\eqref{form67}. We will use the shorthand
\begin{displaymath} \Delta := 2^{-(j + 1)U} \quad \text{and} \quad \Delta(\alpha) := 2^{-\ceil{\alpha \ell(j + 1)}T}. \end{displaymath}
To start constructing the sets $P_{i}^{j + 1}$, define first 
\begin{displaymath} \mathcal{P}_{\mathrm{sing}} := \mathcal{P}^{j + 1}_{\mathrm{sing}} := \{p \in \mathcal{D}_{\Delta}(P) : |\mathcal{D}_{\Delta}(P \cap \mathbf{Q}(p))| = 1\}, \end{displaymath}
see Figure \ref{fig1}. Here $\mathbf{Q}(p) \in \mathcal{D}_{2^{-jU}}(\R^{d})$ is the unique cube containing $p$.

To proceed, we make a few geometric observations. First,
\begin{displaymath} \diam(f(P \cap p)) \lesssim_{\alpha,d} C\Delta^{\alpha} = C2^{-\alpha \ell (j + 1)T} \leq C2^{T} \cdot 2^{-\ceil{\alpha \ell(j + 1)}T}, \end{displaymath}
so
\begin{displaymath} |\mathcal{D}_{\Delta(\alpha)}(f(P \cap p))| \leq A \lesssim_{\alpha,C,d,D,T} 1, \qquad p \in \mathcal{P}_{\mathrm{sing}}. \end{displaymath}
Write
\begin{displaymath} f\mathcal{P}_{\mathrm{sing}} := \bigcup_{p \in \mathcal{P}_{\mathrm{sing}}} \mathcal{D}_{\Delta(\alpha)}(f(P \cap p)). \end{displaymath}
Then, observe that there exists a constant $A = A(\alpha,c,C,d,D,T) > 0$ such that
\begin{equation}\label{form73} |f\mathcal{P}_{\mathrm{sing}} \cap \mathbf{Q}| \leq A, \qquad \mathbf{Q} \in \mathcal{D}_{2^{-\ceil{\alpha \ell j}T}}(\R^{D}). \end{equation} 
The moral is that the centres (or any other representative points in $P$) of the cubes in $\mathcal{P}_{\mathrm{sing}}$ can be partitioned into $\lesssim_{d} 1$ many $2^{-jU}$-separated sets, and $f$ maps each of them to a set with separation
\begin{displaymath} \geq c2^{-\alpha jU} \geq c \cdot 2^{-\ceil{\alpha j \ell}T}, \end{displaymath}
where the right hand side is about the side-length of $\mathbf{Q}$. A little more care is needed, because $f\mathcal{P}_{\mathrm{sing}}$ contains all the cubes in a neighbourhood of $\{f(P \cap p) : p \in \mathcal{P}_{\mathrm{sing}}\}$. We leave the details to the reader. Now we determine that the constant $\mathbf{A}$ in \eqref{form66} is
\begin{displaymath} \mathbf{A} := \max\{\mathbf{A}_{0},A + 1\}. \end{displaymath} 

By \eqref{form73}, we may form $A$ families $\mathcal{S}_{1},\ldots,\mathcal{S}_{A} \subset f\mathcal{P}_{\mathrm{sing}}$ by selecting at most one element of $f\mathcal{P}_{\mathrm{sing}}$ inside every cube $\mathbf{Q} \in \mathcal{D}_{2^{-\ceil{\alpha \ell j}T}}(\R^{D})$, and such that
\begin{equation}\label{form69} f\mathcal{P}_{\mathrm{sing}} = \bigcup_{k = 1}^{A} \mathcal{S}_{k}. \end{equation}

\begin{figure}[t]
    \begin{center}
        \begin{overpic}[scale=0.7]{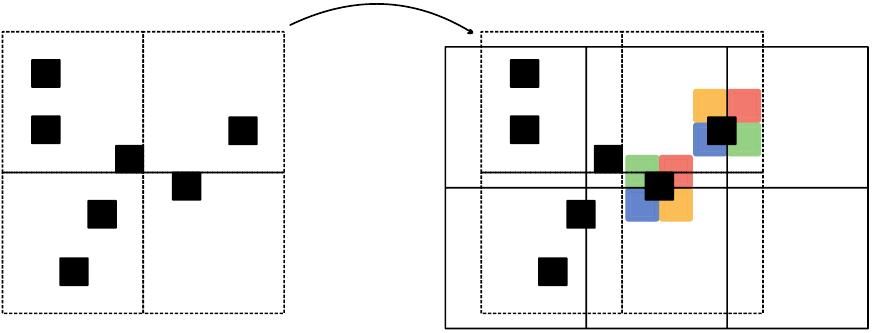}
        \put(36,39){\tiny{$f(y) = x + y$}}
        \put(20,13){\tiny{$p \in \mathcal{P}_{\mathrm{sing}}$}}
        \put(72,10){\tiny{$f\mathcal{P}_{\mathrm{sing}}$}}

        \end{overpic}
        \caption{The case of Lemma \ref{lemma10} where $f$ is a translation by $x$. The scales on the left are $2^{-jU}$ and $2^{-(j + 1)U} = \Delta$, and the two "lonely" $\Delta$-squares form $\mathcal{P}_{\mathrm{sing}}$. The set $f\mathcal{P}_{\mathrm{sing}}$ consists of all the coloured squares, and each colour represents one of the families $\mathcal{S}_{k}$. }
        \label{fig1}
    \end{center}
\end{figure}

 We now set
\begin{equation}\label{form71} P_{i,k}^{j} := P_{i}^{j} \cap f^{-1}(\cup \mathcal{S}_{k}), \qquad 1 \leq i \leq M_{j}, \, 1 \leq k \leq A. \end{equation}
With this definition, $P_{i}^{j} \cap (\cup \mathcal{P}_{\mathrm{sing}})$ is covered by the new sets $P_{i,k}^{j}$:
\begin{claim}\label{c3} $P_{i}^{j} \cap (\cup \mathcal{P}_{\mathrm{sing}}) \subset \bigcup_{1 \leq k \leq A} P_{i,k}^{j}$ for all $1 \leq i \leq M_{j}$. \end{claim}

\begin{proof} Fix $x \in P_{i}^{j} \cap (\cup \mathcal{P}_{\mathrm{sing}})$. Then $f(x)$ is contained in one of the cubes $f\mathcal{P}_{\mathrm{sing}}$. By \eqref{form69}, $f(x)$ is contained in $\cup \mathcal{S}_{k}$ for some $1 \leq k \leq A$. Now $x \in P_{i}^{j}$ by \eqref{form71}.  \end{proof} 

We still need to cover $P_{i}^{j} \, \setminus \, (\cup \mathcal{P}_{\mathrm{sing}})$, but this is straightforward. We define
\begin{equation}\label{form70} \bar{P}_{i}^{j + 1} := P_{i}^{j} \, \setminus \, (\cup \mathcal{P}_{\mathrm{sing}}), \qquad 1 \leq i \leq M_{j}. \end{equation} 
Then, we define the family $\{P_{i}^{j + 1}\}_{1 \leq i \leq M_{j + 1}}$ by re-indexing both sets $P_{i,k}^{j}$ and $\bar{P}_{i}^{j + 1}$ into a single finite sequence. Evidently,
\begin{displaymath} M_{j + 1} \leq AM_{j} + M_{j} = (A + 1)M_{j} \leq \mathbf{A}^{j + 2}. \end{displaymath}
Moreover, Claim \ref{c3} and \eqref{form70} combined show that each $P_{i}^{j}$ is contained in the union of the new sets $P_{i}^{j + 1}$. Therefore the same is true of $P$, by using \eqref{form66} inductively.

We have now established \eqref{form66} at index $j + 1$, and it remains to establish \eqref{form67}. To this end, fix $1 \leq i \leq M_{j + 1}$ and $x \in P_{i}^{j + 1}$. Assume first that $x \notin \cup \mathcal{P}_{\mathrm{sing}}$, equivalently
\begin{displaymath} \s_{2^{-U}}(P,x \mid \Delta) = \s_{2^{-U}}(P,x \mid 2^{-jU}) + 1. \end{displaymath} 
Then, we may apply \eqref{form67} inductively (and the fact that each $P_{i}^{j + 1}$ is contained in one of the sets $P_{i}^{j}$) to deduce that
\begin{align*} \s_{2^{-T}}(f(P_{i}^{j + 1}),f(x) \mid \Delta(\alpha)) & \leq \s_{2^{-T}}(f(P_{i}^{j + 1}),f(x) \mid 2^{-\ceil{\alpha \ell j}T}) + \ceil{\alpha \ell}\\
& \leq \ceil{\alpha \ell} \cdot \s_{2^{-U}}(P,x \mid 2^{-jU}) + \ceil{\alpha \ell}\\
& = \ceil{\alpha \ell} \cdot \s_{2^{-U}}(P,x \mid \Delta).  \end{align*} 
This completes the proof of \eqref{form67} in the case $x \notin \cup \mathcal{P}_{\mathrm{sing}}$. 

Assume next that $x \in P_{i}^{j + 1} \cap (\cup \mathcal{P}_{\mathrm{sing}})$. Recall from \eqref{form70} that the sets $\bar{P}_{i}^{j + 1}$ are disjoint from $\cup \mathcal{P}_{\mathrm{sing}}$, so we infer that $P_{i}^{j + 1} = P_{i',k}^{j}$ for one of the sets $P_{i',k}^{j} = P_{i'}^{j} \cap f^{-1}(\cup \mathcal{S}_{k})$ defined at \eqref{form71}. Therefore $f(x) \in \cup \mathcal{S}_{k}$. By definition, every cube $\mathbf{Q} \in \mathcal{D}_{2^{-\ceil{\alpha \ell j}T}}(\R^{D})$ contains at most one cube of $\mathcal{S}_{k}$. In particular, this holds for $Q_{\ceil{\alpha \ell j}T}(f(x))$, the unique cube containing $f(x)$:
\begin{displaymath} |\{p \in \mathcal{S}_{k} : p \subset Q_{\ceil{\alpha \ell j}T}(f(x))\}| = 1. \end{displaymath} 
Next, note that $f(P_{i',k}^{j}) \subset \cup \mathcal{S}_{k}$, so the preceding implies
\begin{displaymath} |\mathcal{D}_{\Delta(\alpha)}(f(P_{i',k}^{j}) \cap Q_{\ceil{\alpha \ell j}T}(f(x)))| = 1. \end{displaymath}
Therefore, using that $P_{i',k}^{j} \subset P_{i'}^{j}$, and then \eqref{form67} inductively,
\begin{align*} \s_{2^{-T}}(f(P_{i',k}^{j}),f(x) \mid \Delta(\alpha)) & \leq \s_{2^{-T}}(f(P_{i'}^{j}),f(x) \mid 2^{-\ceil{\alpha \ell j}T})\\
& \leq \ceil{\alpha \ell} \cdot \s_{2^{-U}}(P,x \mid 2^{-jU})\\
& \leq \ceil{\alpha \ell} \cdot \s_{2^{-U}}(P,x \mid \Delta).  \end{align*} 
In fact, the last "$\leq$" is an equality because $x \in \cup \mathcal{P}_{\mathrm{sing}}$. This completes the proof of \eqref{form67} in the case $x \in \cup \mathcal{P}_{\mathrm{sing}}$, and therefore the proof of Lemma \ref{lemma10}. \end{proof} 

We are now equipped to prove Theorem \ref{thm2}:

\begin{proof}[Proof of Theorem \ref{thm2}] By symmetry, it suffices to prove that $\Sd f(K) \leq \Sd K$. In the case $\Sd f(K) = 0$, there is nothing to prove. Let $T \geq 1$ and $s > 0$ such that $\mathcal{S}^{s,T}_{\infty}(f(K)) > 0$. It suffices to prove that $\Sd K \geq s$.

We want to reduce matters to a situation where $K \subset Q_{d}$ for some $Q_{d} \in \mathcal{D}_{1}(\R^{d})$. To this end, note that $f(K)$ is a countable union of the images $f(K \cap Q_{d})$ for $Q_{d} \in \mathcal{D}_{1}(\R^{d})$. Therefore $\mathcal{S}^{s,T}_{\infty}f(K \cap Q_{d}) > 0$ for some $Q_{d} \in \mathcal{D}_{1}(\R^{d})$. We replace $K$ by $K \cap Q_{d}$ without changing notation. 

Let $\mathbf{A}= \mathbf{A}(\alpha,c,C,d,D,T) \geq 1$ be the constant from Lemma \ref{lemma10}, and write $\mathbf{B} := \log_{2}\mathbf{A} + 1$. Next, fix $\ell \in \N$ so large that $\alpha \ell \geq 1$ and $s - \mathbf{B}/\ceil{\alpha \ell} > 0$, and write $U = \ell T$. Let $\{P_{j}\}_{j \in \N}$ and $\{a_{j}\}_{j \in \N} \subset [0,\infty)$ be such that
\begin{equation}\label{form65} \sum_{j \in \N} a_{j}\mathbf{1}_{P_{j}} \geq \mathbf{1}_{K}. \end{equation}
We claim that for arbitrary $\{m_{j}\}_{j \in \N} \subset \Z$ it holds
\begin{equation}\label{form63} \sum_{j \in \N} a_{j}\rho(P_{j},m_{j},s - \mathbf{B}/\ceil{\alpha \ell},U) \geq \mathbf{A}^{-1}\mathcal{S}^{s,T}_{\infty}(f(K)). \end{equation}
This will prove that $\mathcal{S}^{s - \mathbf{B}/\ceil{\alpha \ell},U}_{\infty}(K) > 0$. In particular, for each $\sigma < s$, there exists $U = \ell T$ such that $\mathcal{S}^{\sigma,U}_{\infty}(K) > 0$. This gives $\Sd K \geq s$, as desired.

When proving \eqref{form63}, we may assume that 
\begin{equation}\label{form64} \rho(P_{j},m_{j},s - \mathbf{B}/\ceil{\alpha \ell},U) \leq 1, \qquad j \in \N. \end{equation}
Indeed, otherwise replace the triples $(P_{j},a_{j},m_{j})$ failing the inequality \eqref{form64} with triples $(Q_{d},a_{j},0)$. Then \eqref{form65} remains valid (since $K \subset Q_{d}$), but the value of the sum \eqref{form63} decreases, since $\rho(Q_{d},0,s - \mathbf{B}/\ceil{\alpha \ell},U) = 1$.

We may additionally assume that $P_{j} \subset K$, otherwise replacing $P_{j}$ by $K \cap P_{j}$.

By Lemma \ref{lemma10}, we may decompose each $P_{j}$ as
\begin{displaymath} P_{j} \subset \bigcup_{i = 1}^{M_{j}} P_{j}^{i}, \qquad M_{j} \leq \mathbf{A}^{m_{j} + 1}, \end{displaymath}
in such a way that, writing $\delta_{j} := 2^{-\ell m_{j}T}$ and $\delta_{j}(\alpha) := 2^{-\ceil{\alpha \ell m_{j}}T}$,
\begin{displaymath} \|f(P_{j}^{i})\|^{2^{-T}}_{\infty,\delta_{j}(\alpha)} \leq \ceil{\alpha \ell} \cdot \|P_{j}\|_{\infty,\delta_{j}}^{2^{-U}}, \qquad 1 \leq i \leq M_{j}. \end{displaymath} 
Evidently, $\sum_{j} \sum_{i} a_{j}\mathbf{1}_{f(P_{j}^{i})} \geq \mathbf{1}_{f(K)}$, so we may infer from the definition $\mathcal{S}^{s,T}_{\infty}(f(K))$ that
\begin{align*} \mathcal{S}^{s,T}_{\infty}(f(K)) & \leq \sum_{j \in \N} \sum_{i = 1}^{M_{j}} a_{j}\rho(f(P^{i}_{j}),\ceil{\alpha \ell m_{j}},s,T) = \sum_{j \in \N} \sum_{i = 1}^{M_{j}} a_{j}2^{\|f(P_{j}^{i})\|^{2^{-T}}_{\infty,\delta_{j}(\alpha)} - \ceil{\alpha \ell m_{j}}s}\\
& \leq \sum_{j \in \N} a_{j}\mathbf{A}^{m_{j} + 1} 2^{\ceil{\alpha \ell} \cdot \|P_{j}\|^{2^{-U}}_{\infty,\delta_{j}} - \ceil{\alpha \ell m_{j}}s} \leq \mathbf{A} \sum_{j \in \N} a_{j}2^{\ceil{\alpha \ell} \cdot (\|P_{j}\|_{\infty,\delta_{j}}^{2^{-U}} - m_{j}(s - \mathbf{B}/\ceil{\alpha \ell}))}. \end{align*}
In the final inequality we used $\ceil{\alpha \ell m_{j}}s \geq \ceil{\alpha \ell}m_{j} s - m_{j}$, and $\mathbf{B} = \log_{2} \mathbf{A} + 1$. Our assumption \eqref{form64} is equivalent to $\|P_{j}\|_{\infty,\delta_{j}}^{2^{-U}} - m_{j}(s - \mathbf{B}/\ceil{\alpha \ell}) \leq 0$. Therefore the inequality above remains valid if $\ceil{\alpha \ell} \geq 1$ is replaced by "$1$". This proves \eqref{form63}. \end{proof} 

\section{Splitting measures}\label{s:SplittingMeasures}

In this section we define a measure-theoretic analogue of "sets with positive $s$-splitting content".

\subsection{Splitting number of a measure} In addition to the pointwise and maximal splitting numbers from Definition \ref{def:pointwiseSplitting}, we now define a splitting number $\|\mu\|_{\delta}$ for each Borel probability measure $\mu$ on $[0,1)^{d}$. From this point on, all measures discussed in the paper are Borel measures. The idea behind the definition is the following:
\begin{itemize}
\item If $P$ is a Borel set such that $\|P\|_{\infty,\delta} \ll \|\mu\|_{\delta}$, then $\mu(P)$ is very small.
\end{itemize} 

\begin{definition}[Splitting number of a measure]\label{def:splittingScales} Fix $T \geq 1$, and let $\mu$ be a probability measure on $[0,1)^{d}$. Let also $n \in \N \cup \{0\}$, and write $\delta := 2^{-nT}$. We write
\begin{equation}\label{form1} \|\mu\|^{2^{-T}}_{\delta} := \max\{\s \in \N \cup \{0\} : \mu(P) \leq 2^{\|P\|_{\infty,\delta} - \s} \text{ for all Borel } P \subset [0,1)^{d}\}. \end{equation}
We will typically abbreviate $\|\mu\|^{2^{-T}}_{\delta} =: \|\mu\|_{\delta}$. For $\emptyset \neq P \subset [0,1)^{d}$, we also define
\begin{displaymath} \|P\|_{\delta} := \|\mu_{P}\|_{\delta}, \end{displaymath}
where $\mu_{P}$ is the uniform probability on $\cup \mathcal{D}_{2^{-nT}}(P)$.
\end{definition}

We take a few moments to discuss the basic properties of Definition \ref{form1}.

\begin{remark}\label{rem3} The value $\|\mu\|_{\delta}$ only depends on the values $\mu(Q)$ for $Q \in \mathcal{D}_{\delta}$. This is because the right hand side of \eqref{form1} would remain unchanged if we only required the inequality $\mu(P) \leq 2^{\|P\|_{\infty,\delta} - \s}$ to hold for unions of $\delta$-cubes. This is based on the following facts, valid for $P \subset [0,1)^{d}$: $\mu(P) \leq \mu(\cup \mathcal{D}_{\delta}(P))$ and $\|P\|_{\infty,\delta} = \|\cup \mathcal{D}_{\delta}(P)\|_{\infty,\delta}$.   \end{remark} 
  
\begin{proposition} Let $\mu$ be a probability measure on $[0,1)^{d}$, and write $P := \cup \mathcal{D}_{\delta}(\mu)$. Then, 
\begin{equation}\label{form8} \|\mu\|_{\delta} \in \{0,\ldots,\|P\|_{\infty,\delta}\}. \end{equation} \end{proposition}

\begin{proof} Write $\s := \|\mu\|_{\delta}$, and test the inequality $\mu(P) \leq 2^{\|P\|_{\infty,\delta} - \s}$ with $P = \cup \mathcal{D}_{\delta}(\mu)$, so that $\mu(P) = 1$. Thus $2^{\|P\|_{\infty,\delta} - \s} \geq 1$, or in other words $\s \leq \|P\|_{\infty,\delta}$. \end{proof}

Since $\|P\|_{\infty,\delta} \leq \|[0,1)^{d}\|_{\infty,\delta} \leq n$ for $\delta = 2^{-nT}$, a corollary of \eqref{form8} is that
\begin{displaymath} \|\mu\|_{\delta} \in \{0,\ldots,n\}, \qquad \delta = 2^{-nT}. \end{displaymath}
Splitting numbers increase in a controlled fashion as the scale depth increases:

 \begin{proposition}\label{prop9} Let $T \geq 1$, $0 \leq m \leq n$, and let $\mu$ be a probability measure on $[0,1)^{d}$. Then,
 \begin{displaymath} \|\mu\|_{2^{-mT}} \leq \|\mu\|_{2^{-nT}} \leq \|\mu\|_{2^{-mT}} + (n - m). \end{displaymath}  \end{proposition} 
 
 \begin{proof} Abbreviate $\Delta := 2^{-mT}$ and $\delta := 2^{-nT}$. To prove the first inequality, we need to verify that $\s = \|\mu\|_{\Delta}$ is an admissible value in the definition of $\|\mu\|_{\delta}$. To see this, fix a Borel set $P \subset [0,1)^{d}$. We need to show that
 \begin{displaymath} \mu(P) \leq 2^{\|P\|_{\infty,\delta} - \|\mu\|_{\Delta}}. \end{displaymath} 
 Consider $P_{\Delta} := \cup \mathcal{D}_{\Delta}(P)$, and note that $\|P_{\Delta}\|_{\infty,\Delta} \leq \|P\|_{\infty,\delta}$. Therefore 
 \begin{displaymath} \mu(P) \leq \mu(P_{\Delta}) \leq 2^{\|P_{\Delta}\|_{\infty,\Delta} - \|\mu\|_{\Delta}} \leq 2^{\|P\|_{\infty,\delta} - \|\mu\|_{\Delta}}, \end{displaymath}
 using the definition of $\|\mu\|_{\Delta}$ in the penultimate inequality.
 
 We then proceed to the second inequality. If $\|\mu\|_{\delta} - (n - m) \leq 0$, the inequality follows from $\|\mu\|_{\Delta} \geq 0$. In the opposite case, we need to show that the choice $\s = \|\mu\|_{\delta} - (n - m)$ is admissible in the definition of $\|\mu\|_{\Delta}$. To see this, again fix a Borel set $P \subset [0,1)^{d}$. We need to verify that
 \begin{displaymath} \mu(P) \leq 2^{\|P\|_{\infty,\Delta} - \|\mu\|_{\delta} + (n - m)}. \end{displaymath}
 This follows from the definition of $\|\mu\|_{\delta}$, and $\|P\|_{\infty,\delta} \leq \|P\|_{\infty,\Delta} + (n - m)$. \end{proof}
 
 Taking convex combinations cannot decrease splitting numbers:
 
 \begin{proposition}\label{prop13} Let $T \geq 1$, $n,\s \in \N \cup \{0\}$, and write $\delta := 2^{-nT}$. Let $\{\mu_{j}\}_{j \in J}$ be a family of probability measures on $[0,1)^{d}$ with $\|\mu_{j}\|_{\delta} \geq \s$, and let $\{\lambda_{j}\}_{j \in J} \subset [0,1]$ with $\sum_{j \in J} \lambda_{j} = 1$. Write $\mu := \sum_{j \in J} \lambda_{j}\mu_{j}$. Then, $\|\mu\|_{\delta} \geq \s$.
 \end{proposition}
 
\begin{proof} Fix a Borel set $P \subset [0,1)^{d}$, and note that
 \begin{displaymath} \mu(P) = \sum_{j \in J} \lambda_{j}\mu_{j}(P) \leq \sum_{j \in J} \lambda_{j}2^{\|P\|_{\infty,\delta} - \s} = 2^{\|P\|_{\delta,\infty} - \s}. \end{displaymath} 
 Therefore $\|\mu\|_{\delta} \geq \s$. \end{proof} 
 
 Splitting numbers have some "continuity" under deforming $\mu$:
 
 \begin{proposition}\label{prop14} Let $T \geq 1$, $n \in \N \cup \{0\}$, and $\alpha > 0$. Write $\delta := 2^{-nT}$. Let $\mu,\nu$ be be probability measures on $[0,1)^{d}$ with the property that $\alpha \nu(p) \leq \mu(p)$ for all $p \in \mathcal{D}_{\delta}(\nu)$. Then,
 \begin{displaymath} \|\nu\|_{\delta} \geq \|\mu\|_{\delta} - \ceil{\log_{2}(1/\alpha)}. \end{displaymath} 
 \end{proposition} 
 
 \begin{proof} Let $P = \cup \mathcal{P} \subset [0,1)^{d}$ be a Borel set, where $\mathcal{P} \subset \mathcal{D}_{\delta}$. It suffices to prove that $\nu(P) \leq \alpha^{-1} \cdot 2^{\|P\|_{\infty,\delta}-\|\mu\|_{\delta}}$. Replacing $\mathcal{P}$ by $\mathcal{P} \cap \mathcal{D}_{\delta}(\nu)$ if necessary, we may assume that $\mathcal{P} \subset \mathcal{D}_{\delta}(\nu)$. Now, using the assumed comparison between $\nu(p)$ and $\mu(p)$, and eventually the definition of $\|\mu\|_{\delta}$,
 \begin{displaymath} \nu(P) \leq \alpha^{-1}\mu(P) \leq \alpha^{-1} \cdot 2^{\|P\|_{\infty,\delta} - \|\mu\|_{\delta}} = 2^{\|P\|_{\infty,\delta} - \|\mu\|_{\delta} + \log_{2}(1/\alpha)}. \end{displaymath}
 Therefore $\|\nu\|_{\delta} \geq \|\mu\|_{\delta} - \ceil{\log_{2}(1/\alpha)}$.   \end{proof}

\subsection{The notion of $s$-splitting measures, and its variants}\label{s:sSplitting} We next introduce the key notion of $s$-splitting measures. Their relationship with splitting dimension will be clarified in Section \ref{s:Frostman}.

 \begin{definition}[$(s,2^{-T},C)$-splitting measure]\label{def:sSplitting} Fix $s \geq 0$, $T \in \N$, and $C > 0$. A probability measure $\mu$ on $[0,1)^{d}$ is called \emph{$(s,2^{-T},C)$-splitting} if
 \begin{equation}\label{form3} \|\mu\|^{2^{-T}}_{2^{-nT}} \geq sn - C, \qquad n \in \N. \end{equation}
 We call $\mu$ simply \emph{$s$-splitting} if it is $(s,2^{-T},C)$-splitting for some $T \in \N$ and $C > 0$.
  
 If \eqref{form3} only holds for scales $2^{-nT} \geq \delta$, then $\mu$ is called $(\delta,s,2^{-T},C)$-splitting. 
 
 Finally, we say that a set $\emptyset \neq P \subset [0,1)^{d}$ is $(\delta,s,2^{-T},C)$-splitting if the uniform measure on $\cup \mathcal{D}_{\delta}(P)$ is $(\delta,s,2^{-T},C)$-splitting.  \end{definition} 
 
 \begin{remark}\label{rem4} A word of warning: if $P \subset [0,1)^{d}$ is $(\delta,s,2^{-T},C)$-splitting with $\delta = 2^{-nT}$, it need not hold that
 \begin{displaymath} \|P\|_{2^{-hT}} \geq sh - C, \qquad h \in \{0,\ldots,n\}. \end{displaymath}
 This is because $\|P\|_{2^{-hT}}$ refers to the splitting number of the uniform measure $\mu_{h}$ on $\cup \mathcal{D}_{2^{-hT}}(P)$. The correct version is that $\|\mu_{n}\|_{2^{-hT}} \geq sh - C$ for all $h \in \{0,\ldots,n\}$, where $\mu_{n}$ is the uniform measure $\mu_{n}$ on $\cup \mathcal{D}_{\delta}(P)$. \end{remark} 
 
 For future reference, we define two variants of the $s$-splitting property:
 
 \begin{definition}[$(\delta,s,2^{-T},C)$-splitting regular measure]\label{def:splittingRegularity} Fix $s \geq 0$, $n,T \in \N,C > 0$. Write $\delta := 2^{-nT}$. A probability measure $\mu$ on $[0,1)^{d}$ is called \emph{$(\delta,s,2^{-T},C)$-splitting regular} if
\begin{displaymath} sh - C \leq \|\mu\|^{2^{-T}}_{2^{-hT}} \leq sh + C, \qquad h \in \{0,\ldots,n\}. \end{displaymath}
We say that a set $\emptyset \neq P \subset [0,1)^{d}$ is $(\delta,s,2^{-T},C)$-splitting regular if the uniform measure on $\cup \mathcal{D}_{\delta}(P)$ is $(\delta,s,2^{-T},C)$-splitting regular. 
\end{definition} 

To introduce a further variant of $s$-splitting measures, a few new pieces of notation:

 \begin{notation} For a dyadic cube $Q \subset [0,1)^{d}$, let $S_{Q} \colon Q \to [0,1)^{d}$ be the rescaling map. If $\mu$ is a measure on $[0,1)^{d}$, and $Q$ is a dyadic cube with $\mu(Q) > 0$, we write 
 \begin{displaymath} \mu^{Q} := \mu(Q)^{-1}S_{Q}(\mu|_{Q}). \end{displaymath} \end{notation} 

\begin{definition}[All scales $(\delta,s,2^{-T},C)$-splitting measure]\label{def:allScales} Fix $s \geq 0$, $n,T \in \N,C > 0$. Write $\delta := 2^{-nT}$. A probability measure $\mu$ on $[0,1)^{d}$ is called \emph{all scales $(\delta,s,2^{-T},C)$-splitting} if $\mu^{Q}$ is $(\delta/\Delta,s,2^{-T},C)$-splitting for all $\Delta = 2^{-kT}$, $k \in \{0,\ldots,n\}$, and $Q \in \mathcal{D}_{\Delta}(\mu)$.

We say that a set $\emptyset \neq P \subset [0,1)^{d}$ is all scales $(\delta,s,2^{-T},C)$-splitting if the uniform measure on $\cup \mathcal{D}_{\delta}(P)$ is all scales $(\delta,s,2^{-T},C)$-splitting. 
 \end{definition}
 
 We record that the $(s,2^{-T},C)$-splitting property is robust under passing to fat subsets:
\begin{proposition}\label{prop11} Let $\mu$ be an $(s,2^{-T},C)$-splitting measure on $[0,1)^{d}$, and let $E \subset [0,1)^{d}$ be a Borel set with $\mu(E) \geq c > 0$. Then the renormalised restriction $\mu_{E} := \mu(E)^{-1}\mu|_{E}$ is $(s,2^{-T},C + \ceil{\log_{2} (1/c)})$-splitting.
\end{proposition}

\begin{proof} Since $\mu_{E}(Q) \leq c^{-1}\mu(Q)$ for all dyadic cubes $Q \subset [0,1)^{d}$, the claim follows immediately from Proposition \ref{prop14}. \end{proof} 

\subsection{Almost covering vs. the $s$-splitting property} This section is mainly intended for expert readers in discretised incidence geometry. The motivation is that the notion of $(\delta,s)$-Frostman sets (see eg. \cite[Definition 2.3]{MR5057673}) is known to be fairly robust under increasing the scale $\delta$. Very informally speaking, a $(\delta,s)$-Frostman set is a $(\Delta,s)$-Frostman set for $\Delta \in [\delta,1]$, but a rigorous version of this statement requires uniformity at scale $\Delta$ (see \cite[Lemma 2.18]{MR5057673}).

The purpose of this section is to prove an $s$-splitting analogue of (a general version) of the principle described above for $s$-Frostman sets. We formulate the uniformity hypotheses required in the result in terms of the following \emph{almost covering} property.
 
  \begin{definition}[$\alpha$-almost cover]\label{def:almostCover} Let $\delta,\Delta \in 2^{-\N \cup \{0\}}$ with $\delta \leq \Delta$, and let $\alpha > 0$. Let $J \neq \emptyset$ be a finite index set, and let $\{P_{j}\}_{j \in J}$ be a family of subsets of $[0,1)^{d}$. A family $\mathcal{Q} \subset \mathcal{D}_{\Delta}$ is a \emph{$\alpha$-almost cover of $\{P_{j}\}_{j \in J}$} if the following properties hold for some $\mathfrak{m} \in 2^{\N}$:
 \begin{itemize}
 \item[$(\alpha_{1})$] $|\{(j,p) \in J \times \mathcal{D}_{\delta} : p \in \mathcal{D}_{\delta}(P_{j} \cap Q)\}| \geq \mathfrak{m}$ for all $Q \in \mathcal{Q}$;
 \item[$(\alpha_{2})$] $\mathfrak{m}|\mathcal{Q}| \geq \alpha \sum_{j \in J} |P_{j}|_{\delta}$.
 \end{itemize}
\end{definition}

\begin{proposition}\label{prop12} Let $T \geq 1$, $n \in \N \cup \{0\}$, and write $\delta := 2^{-nT}$. Let $\{P_{j}\}_{j \in J}$ be a family of non-empty subsets of $[0,1)^{d}$, and let $\mu_{j}$ be uniform measure on $\cup \mathcal{D}_{\delta}(P_{j})$. 

Let $\Delta = 2^{-mT}$ for some $m \in \{0,\ldots,n\}$, let $\alpha > 0$, and let $\mathcal{Q} \subset \mathcal{D}_{\Delta}$ be an $\alpha$-almost cover of $\{P_{j}\}_{j \in J}$. Let $\mu_{\mathcal{Q}}$ be uniform measure on $\cup \mathcal{Q}$. Then,
\begin{displaymath} \|\mu_{\mathcal{Q}}\|_{2^{-hT}} \geq \min_{j \in J} \|\mu_{j}\|_{2^{-hT}} - \ceil{\log_{2}(1/\alpha)}, \qquad 0 \leq h \leq m. \end{displaymath}
In particular, if each $P_{j}$ is $(\delta,s,2^{-T},C)$-splitting for some $C,s \geq 0$, then $\mathcal{Q}$ is $(\Delta,s,2^{-T},C')$-splitting with $C' = C + \ceil{\log_{2}(1/\alpha)}$.
\end{proposition} 

\begin{proof} Let $\mu_{j}$ the uniform measure on $\cup \mathcal{D}_{\delta}(P_{j})$, write $M := \sum_{j \in J} |P_{j}|_{\delta}$, and consider
\begin{displaymath} \mu := \sum_{j} \frac{|P_{j}|_{\delta}}{M} \cdot \mu_{j}. \end{displaymath}
Then $\mu$ is a convex combination of the measures $\mu_{j}$, so Proposition \ref{prop13} applied at scale $2^{-hT}$ implies
\begin{displaymath} \|\mu\|_{2^{-hT}} \geq \min_{j \in J} \|\mu_{j}\|_{2^{-hT}}, \qquad 0 \leq h \leq n. \end{displaymath}
Using the $\alpha$-almost covering properties ($\alpha_{1}$)-($\alpha_{2}$),
\begin{displaymath} \mu(Q) = \sum_{j \in J} \frac{|\{p \in \mathcal{D}_{\delta}(P_{j}) : p \subset Q\}|}{M} \stackrel{\textup{($\alpha_{1}$)}}{\geq} \frac{\mathfrak{m}}{M} \stackrel{\textup{($\alpha_{2}$)}}{\geq} \frac{\alpha}{|\mathcal{Q}|} = \alpha \mu_{\mathcal{Q}}(Q), \qquad Q \in \mathcal{Q}. \end{displaymath}
The same inequality remains true for all $Q \in \mathcal{D}_{\Delta}$, since then $\mu_{\mathcal{Q}}(Q) = 0$ for $Q \notin \mathcal{Q}$. Consequently, $\mu(R) \geq \alpha \mu_{\mathcal{Q}}(R)$ for all $R \in \mathcal{D}_{2^{-hT}}$, for all $0 \leq h \leq m$. Now it follows from Proposition \ref{prop14} that $\|\mu_{\mathcal{Q}}\|_{2^{-hT}} \geq \|\mu\|_{2^{-hT}} - \ceil{\log_{2}(1/\alpha)}$ for $0 \leq h \leq m$. \end{proof}

\subsection{Examples of $s$-splitting measures}\label{s:FrostmanAndRegular} The arguments in this section closely parallel those we have already encountered in Section \ref{s:comparison}. We start by comparing the notion of $(s,2^{-T},C)$-splitting measures to the notion of $s$-Frostman measures.
 \begin{definition} Let $s \geq 0$ and $C \geq 1$. A measure $\mu$ on $\R^{d}$ is \emph{$(s,C)$-Frostman} if 
 \begin{equation}\label{form47} \mu(B(x,r)) \leq Cr^{s}, \qquad x \in \R^{d}, \, r \in (0,1]. \end{equation}
 We call $\mu$ an \emph{$s$-Frostman measure} if $\mu$ is $(s,C)$-Frostman for some $C \geq 1$.
 
 If \eqref{form47} only holds for $r \in [\delta,1]$ or some $\delta \in (0,1]$, then $\mu$ is a \emph{$(\delta,s,C)$-Frostman measure}. \end{definition} 
 
 \begin{proposition}\label{prop5} Let $\mu$ be a $(s,C_{\mathrm{F}})$-Frostman probability measure on $[0,1)^{d}$, and $T \geq 1$. Then $\mu$ is an $(s/d,2^{-T},C)$-splitting measure with $C = \log O_{d}(C_{\mathrm{F}})$. \end{proposition} 
 
 \begin{proof} We need to show that $\|\mu\|_{2^{-nT}} \geq (sn/d - C)$ for all $n \in \N$. Abbreviate $\delta := 2^{-nT}$, and let $P \subset [0,1)^{d}$ be a Borel set. Recall from \eqref{form9a} the inequality
 \begin{equation}\label{form9} |P|_{2^{-nT}} \leq 2^{dT\|P\|_{\infty,\delta}}. \end{equation}
  Now, the Frostman property of $\mu$ yields
 \begin{displaymath} \mu(P) \lesssim_{d} C_{\mathrm{F}} \cdot 2^{dT\|P\|_{\infty,\delta} - nTs} = C_{\mathrm{F}} \cdot 2^{dT(\|P\|_{\infty,\delta} - (s/d)n)}. \end{displaymath}
 Using also that $\mu$ is a probability measure, we obtain
 \begin{displaymath} \mu(P) \leq \min\{1,2^{dT(\|P\|_{\infty,\delta} - (s/d)n + \log O_{d}(C_{\mathrm{F}}))}\} \leq 2^{(\|P\|_{\infty,\delta} - (s/d)n + \log O_{d}(C_{\mathrm{F}}))}. \end{displaymath}
This implies $\|\mu\|_{\delta} \geq (s/d)n - \log O_{d}(C_{\mathrm{F}})$, as claimed. \end{proof} 
 
An upper bound on $\dim_{\mathrm{A}} (\spt \mu)$ increases the exponent $s/d$:

\begin{proposition}\label{prop3} Let $0 \leq s \leq t \leq d$. Let $\mu$ be an $s$-Frostman probability measure with support $\spt K \subset [0,1)^{d}$. Assume that $\dim_{\mathrm{A}} K \leq t$. Then $\mu$ is $(s/\tau)$-splitting for all $\tau > t$. 

Precisely, for every $\tau > t$, there exists $T \geq 1$ (depending on $t,\tau$, and $C_{\mathrm{A}}(K,(t + \tau)/2)$) such that $\mu$ is $(s/\tau,2^{-T},\log O_{d}(C_{\mathrm{F}}))$-splitting, where $C_{\mathrm{F}}$ is the Frostman constant of $\mu$. \end{proposition}

\begin{proof} Fix $T \in \N$ and $\tau > t$, thus $(t + \tau)/2 > t$. We recorded in \eqref{form45} that if $T \in \N$ is sufficiently large (as stated in the proposition), then
\begin{equation}\label{form7} |P \cap K|_{2^{-nT}} \leq 2^{\tau T\|P\|_{\infty,2^{-nT}}}, \qquad n \in \N. \end{equation}
By the $s$-Frostman property of $\mu$,
\begin{displaymath} \mu(P) \lesssim_{d} C_{\mathrm{F}} \cdot 2^{\tau T\|P\|_{\infty,2^{-nT}} - nTs} = C_{\mathrm{F}} \cdot 2^{\tau T(\|P\|_{\infty,2^{-nT}} - (s/\tau)n)}. \end{displaymath} 
Taking also $T \in \N$ so large that $\tau T \geq 1$, and using $\mu(P) \leq 1$, this implies
\begin{displaymath} \mu(P) \leq 2^{\|P\|_{\infty,2^{-nT}} - (s/\tau)n + \log_{2}O_{d}(C_{\mathrm{F}})}. \end{displaymath}
We have now shown that $\|\mu\|_{2^{-nT}} \geq (s/\tau)n - \log_{2} O_{d}(C_{\mathrm{F}})$, as desired. \end{proof} 

 Conversely, every $s$-splitting measure with $s > 0$ is Frostman with exponent $s/T$. This is a measure-theoretic counterpart of the content inequality $\mathcal{H}^{s/T}_{\infty}(K) \gtrsim_{d} \mathcal{S}^{s,T}_{\infty}(K)$ observed in Remark \ref{rem6}.

 \begin{proposition}\label{prop2} Let $s \in [0,d]$ and $C > 0$. Every $(s,2^{-T},C)$-splitting probability measure on $[0,1)^{d}$ is $(s/T,O_{d}(2^{C}))$-Frostman. \end{proposition} 
 
\begin{proof} Let $\mu$ be an $(s,2^{-T},C)$-splitting measure on $[0,1)^{d}$. Fix $n \in \N \cup \{0\}$ and $Q \in \mathcal{D}_{2^{-nT}}$. Then $\|Q\|_{\infty,2^{-nT}} = 0$. Therefore, abbreviating $\s := \|\mu\|_{2^{-nT}} \geq sn - C$, 
\begin{displaymath} \mu(Q) \leq 2^{\|Q\|_{\infty,2^{-nT}} - \s} = 2^{-\s} \leq 2^{C} \cdot 2^{-sn} = 2^{C}\ell(Q)^{s/T}. \end{displaymath}
Finally, note that every intersection $[0,1)^{d} \cap B(x,r)$ with $x \in \R^{d}$ and $r \in (0,1]$ can be covered by a collection $\mathcal{Q} \subset \mathcal{D}_{2^{-nT}}$ with $|\mathcal{Q}| \lesssim_{d} 1$, and $r \in [2^{-(n + 1)T},2^{-nT}]$. Therefore,
\begin{displaymath} \mu(B(x,r)) \leq 2^{C} \sum_{Q \in \mathcal{Q}} \ell(Q)^{s/T} \leq 2^{s + C}|\mathcal{Q}| \cdot r^{s/T} = O_{d}(2^{C})r^{s/T}, \end{displaymath} 
as claimed. \end{proof} 

We close this section by recording that the obvious measure on an everywhere $s$-splitting set (Definition \ref{def:uniformlySplittingSet}) is $s$-splitting, provided that the set is a finite union of dyadic cubes. This result will be needed to prove Proposition \ref{prop21} and Theorem \ref{thm1}.

\begin{lemma}\label{prop8} Let $P \subset [0,1)^{d}$ be an everywhere $(s,2^{-T},C)$-splitting set which is also a finite union of dyadic cubes. Then the obvious measure on $P$ is $(s,2^{-T},C)$-splitting. \end{lemma}

\begin{proof} Let $n \in \N$, write $\delta := 2^{-nT}$, and let $P' \subset [0,1)^{d}$ be a Borel set. Let $\nu_{P}$ be the obvious measure on $P$. We need to show that
\begin{equation}\label{form25} \nu_{P}(P') \leq 2^{\|P'\|_{\infty,\delta} - \ceil{sn - C}}. \end{equation}
In proving this, we may assume that $P'$ is a union of $\delta$-cubes, and $P' \subset \cup \mathcal{D}_{\delta}(P)$. Otherwise we may replace $P'$ by $(\cup \mathcal{D}_{\delta}(P')) \cap (\cup \mathcal{D}_{\delta}(P))$: this can only increase the left hand side and decrease the right hand side of the claimed inequality.

Let $\nu_{P'}$ be the obvious measure on $P'$. According to \eqref{form22},
\begin{equation}\label{form24} \frac{\nu_{P}(p)}{\nu_{P'}(p)} = \prod_{i = 0}^{n - 1} \frac{N_{P'}(Q_{iT}(p))}{N_{P}(Q_{iT}(p))}, \qquad p \in \mathcal{D}_{\delta}(P'). \end{equation} 
Note that $N_{P'}(Q_{iT}(p)) \leq N_{P}(Q_{iT}(p))$ for all $0 \leq i \leq n - 1$, since $P' \subset \cup \mathcal{D}_{\delta}(P)$. On the other hand, since $P$ is everywhere $(s,2^{-T},C)$-splitting, there exist $\geq \ceil{ns - C}$ many indices $i \in \{0,\ldots,n - 1\}$ such that $N_{P}(Q_{iT}(p)) \geq 2$. Finally, there are $\leq \|P'\|_{\infty,\delta}$ many indices $i \in \{0,\ldots,n - 1\}$ such that $N_{P'}(Q_{iT}(p)) \geq 2$. Consequently, there are 
\begin{displaymath} \geq \ceil{ns - C} - \|P'\|_{\infty,\delta} \end{displaymath}
many indices where $N_{P}(Q_{iT}(p)) \geq 2$ and $N_{P'}(Q_{iT}(p)) = 1$. The factor in formula \eqref{form24} is $\leq \tfrac{1}{2}$ for all such indices. This proves \eqref{form25} after summing over $p \in \mathcal{D}_{\delta}(P')$. \end{proof} 

\section{Frostman's lemma}\label{s:Frostman}

The purpose of the section is to prove an analogue of Frostman's lemma for splitting dimension and $s$-splitting measures. 

\begin{thm}[Frostman's lemma for splitting dimension]\label{lemma:Frostman} Let $K \subset [0,1)^{d}$ be a compact set with $\Sd K > s > 0$. Then there exists an $s$-splitting probability measure $\mu$ with $\spt \mu \subset K$. \end{thm}

We also have the "easy direction" of Frostman's lemma, stated in Lemma \ref{lemma5}. We first recap the following notation:

\begin{notation} Let $s \geq 0$, $T \geq 1$, and $n \in \N$. For $P \subset \R^{d}$, write
\begin{displaymath} \rho(P,n,s,T) := \rho(P,n,s) := 2^{\|P\|_{\infty,2^{-nT}} - sn}. \end{displaymath} 
\end{notation}

\begin{lemma}\label{lemma5} Let $K \subset \R^{d}$ be a Borel set, and let $\mu$ be a measure on $\R^{d}$ satisfying 
\begin{displaymath} \mu(P) \leq \rho(P,n,s) \end{displaymath}
for all Borel sets $P \subset \R^{d}$, and for all $n \in \Z$. Then $\mathcal{S}^{s}_{\infty}(K) \geq \mu(K)$. \end{lemma}

\begin{proof} Let $\{P_{j}\}_{j \in \N}$, $\{a_{j}\}_{j \in \N}$, and $\{n_{j}\}_{j \in \N}$ be as in the definition of $\mathcal{S}^{s}_{\infty}(K)$. Thanks to Remark \ref{rem5}, we may assume that each $P_{j}$ is a union of dyadic cubes, and in particular Borel.  Now our assumption on $\mu$ yields
\begin{displaymath} \sum_{j = 1}^{\infty} a_{j}\rho(P_{j},n_{j},s) \geq \sum_{j = 1}^{\infty} a_{j}\mu(P_{j}) \geq \mu(K).  \end{displaymath} 
Therefore $\mathcal{S}^{s}_{\infty}(K) \geq \mu(K)$. \end{proof} 

We then start to move towards the proof of Theorem \ref{lemma:Frostman} by first establishing the following $\delta$-discretised variant:

\begin{proposition}\label{prop16} Let $T \geq 1$, $s \geq 0$, $n \in \N$, and write $\delta := 2^{-nT}$. Then, for $\mathcal{P} \subset \mathcal{D}_{\delta}$,
\begin{align}\mathcal{S}^{s}_{\delta,\infty}(\cup \mathcal{P}) & = \max \{\mu(\cup \mathcal{P}) : \mu \text{ is a non-negative measure on $[0,1)^{d}$ and } \notag\\
&\label{form38}  \mu(P') \leq \rho(P',k,s) \text{ for all Borel } P' \subset [0,1)^{d}, \, 0 \leq k \leq n\}. \end{align} 
\end{proposition} 

The proof is based on the following basic result from linear programming, for a reference see \cite[Theorem 4.4.2]{MR2431195}:
\begin{thm}[Strong duality in finite-dimensional linear programming]\label{thm:duality} Let $M,N \in \N$, $A \in \R^{N \times M}$, $b \in \R^{N}$, and $c \in \R^{M}$. Assume that the following maximum exists and is a finite:
\begin{displaymath} \max\{c \cdot x : x \in \R^{M}, \, x \geq 0, \text{ and } Ax \leq b\}. \end{displaymath} 
(The existence includes that at least one vector $x \in \R^{M}$ satisfies the constraints.) Then, this number equals $\min\{b \cdot y : y \in \R^{N},\, y \geq 0, \text{ and } A^{T}y \geq c\}$. \end{thm}

\begin{proof}[Proof of Proposition \ref{prop16}] The straightforward "$\geq$" inequality in \eqref{form38} can be obtained as in the proof of Lemma \ref{lemma5}, we omit the details. We then prove the inequality "$\leq$". To apply Theorem \ref{thm:duality}, we set up notation. Write $M := 2^{dnT}$. With this notation, one can view all functions on $\mathcal{D}_{2^{-nT}}$ as vectors in $\R^{M}$. With this identification, let $\mathbf{c} \cong \mathbf{1}_{\mathcal{P}}$. 

Let $N$ be the cardinality of all non-empty families $\mathcal{P'} \subset \mathcal{D}_{2^{-kT}}$ with $0 \leq k \leq n$. Thus, we may list all these families as $\{\mathcal{P}_{j}\}_{j = 1}^{N}$. For each $j \in \{1,\ldots,N\}$, if $\mathcal{P}_{j} \subset \mathcal{D}_{2^{-n_{j}T}}$, let 
\begin{displaymath} b_{j} := \rho(P_{j},n_{j},s), \qquad P_{j} = \cup \mathcal{P}_{j}. \end{displaymath}
Now $\mathbf{b} = (b_{j})_{j = 1}^{N} \in \R^{N}$.  Finally, let $A \in \R^{N \times M}$ be the matrix whose $j^{th}$ row consists of the $\{0,1\}$-vector in $\R^{M}$ corresponding to the indicator of $\{p \in \mathcal{D}_{2^{-nT}} : p \subset \cup \mathcal{P}_{j}\}$. 

With this notation, we may express $\mathcal{S}_{\delta,\infty}^{s}(P)$ as
\begin{displaymath} \mathcal{S}_{\delta,\infty}^{s}(P) = \min\{ \mathbf{a} \cdot \mathbf{b} : \mathbf{a} \in \R^{N}, \, \mathbf{a} \geq 0 \text{ and } A^{T}\mathbf{a} \geq \mathbf{c}\}, \end{displaymath} 
and the right hand side of \eqref{form38} can be expressed as
\begin{displaymath} \max\{\mathbf{c} \cdot \boldsymbol{\mu} : \boldsymbol{\mu} \in \mathbb{R}^{M}, \, \boldsymbol{\mu} \geq 0, \text{ and } A\boldsymbol{\mu} \leq \mathbf{b}\}. \end{displaymath}
The maximum here exists and is finite, since (i) $\boldsymbol{\mu} = 0$ satisfies the constraints, (ii) we have already seen that the maximum is bounded by $\mathcal{S}^{s}_{\delta,\infty}(P) \leq 1$, and (iii) the set of admissible vectors $\boldsymbol{\mu} \in \R^{M}$ is closed. Therefore the maxima and minima are equal by Theorem \ref{thm:duality}, completing the proof. \end{proof} 

\begin{remark} The reader perhaps thinks that the proof of Theorem \ref{lemma:Frostman} is nearly complete: assuming that $\mathcal{S}^{s}_{\infty}(K) > 0$, cannot we just use Proposition \ref{prop16} to produce a weakly convergent sequence of $(\delta_{n},2^{-T},C)$-splitting measures $\mu_{n}$ whose limit is an $s$-splitting measure $\mu$ supported on $K$? The catch is that the following inequality is not generally true for a "half-open" set $P' = \cup \mathcal{P}'$ which is a union of dyadic cubes $\mathcal{P'} \subset \mathcal{D}_{2^{-nT}}$:
\begin{displaymath} \mu(P') \leq \liminf_{n \to \infty} \mu_{n}(P'). \end{displaymath}
The measure $\mu$ may give excess mass to the boundaries of cubes $p \in \mathcal{P}'$. One can try to remove the issue by replacing $\mu_{n}(P')$ by $\mu_{n}(U)$, where $U \supset P'$ is an open set. Then one ends up asking: is it true that $\rho(U,n,s) \lesssim \rho(P',n,s)$? This is generally not true. Fortunately a more subtle version of this inequality holds, as we will see in Lemma \ref{lemma3}. \end{remark} 

\begin{notation} For a dyadic cube $Q \subset \R^{d}$ (of any generation), we write $\mathcal{N}(Q)$ for the dyadic cubes which have the same generation as $Q$, and whose closures intersect the closure of $Q$. For a family of dyadic cubes $\mathcal{Q}$, we write 
\begin{displaymath} \mathcal{N}(\mathcal{Q}) := \cup \{\mathcal{N}(Q) : Q \in \mathcal{Q}\}. \end{displaymath} \end{notation} 

\begin{lemma}\label{lemma3} Let $n,T \geq 1$, and write $\delta := 2^{-nT}$. Let $\mathcal{P} \subset \mathcal{D}_{\delta}$. Then, we may express
\begin{displaymath} \mathcal{N}(\mathcal{P}) = \bigcup_{k = 1}^{N} \mathcal{P}_{k}, \qquad N = 3^{d}(n + 1)^{d}, \end{displaymath}
where $\mathcal{P}_{k} \subset \mathcal{D}_{\delta}(\R^{d})$, and $\|\mathcal{P}_{k}\|_{\infty,\delta} \leq \|\mathcal{P}\|_{\infty,\delta}$ for all $1 \leq k \leq N$. \end{lemma}

\begin{proof} Every cube $p \in \mathcal{P}$ has at most $3^{d}$ neighbours in $\mathcal{N}(\mathcal{P})$ (including $p$ itself), and these neighbours can be expressed as $p + t_{i}$, where $t_{i} \in \{-\delta,0,\delta\}^{d}$. In other words
\begin{displaymath} \mathcal{N}(\mathcal{P}) = \bigcup_{i = 1}^{3^{d}} \mathcal{P} + t_{i}. \end{displaymath}
Next, we partition each of the sets $\mathcal{P} + t_{i}$ further to obtain the final sets $\mathcal{P}_{k}$. For $p \in \mathcal{D}_{\delta}(\R^{d})$ and $0 \leq j \leq n$, let $Q_{jT}(p)$ be the unique element of $\mathcal{D}_{2^{-jT}}(p)$ containing $p$. Denote further
\begin{displaymath} Q_{jT}(p) := \prod_{h = 1}^{d} I_{jT}^{h}(p), \end{displaymath}  
where $I_{jT}^{h}(p)$ is the $\pi_{h}$-projection (dyadic interval) of $Q_{jT}(p)$ to coordinate $h$. Thus $I_{jT}^{h}(p)$ is the unique interval in $\mathcal{D}_{2^{-jT}}(\R)$ containing $\pi_{h}(p)$.

For $p \in \mathcal{P}$, $t_{i} \in \{-\delta,0,\delta\}^{d}$ and $h \in \{1,\ldots,d\}$ fixed, note that the index set
\begin{displaymath} \mathcal{J}(p,t_{i},h) := \{0 \leq j \leq n : I_{jT}^{h}(p) \neq I_{jT}^{h}(p + t_{i})\} \end{displaymath}
is a (possibly empty) interval. Indeed, if $I_{jT}^{h}(p) \neq I_{jT}^{h}(p + t_{i})$ for some $j$, then certainly $\pi_{h}(p)$ and $\pi_{h}(p + t_{i})$ also occupy distinct intervals of every depth $j' \in \{j,\ldots,n\}$. If $\mathcal{J}(p,t_{i},h) \neq \emptyset$, we write 
\begin{displaymath} j_{h}(p,t_{i}) := \min \mathcal{J}(p,t_{i},h) \in \{0,\ldots,n\}, \end{displaymath}
and we set $j_{h}(p,t_{i}) = 0$ if $\mathcal{J}(p,t_{i},h) = \emptyset$. (We note that $\mathcal{J}(p,t_{i},h) \neq \emptyset$ if and only if the $h^{th}$ coordinate $t_{i}^{h} \neq 0$. In that case at least $n \in \mathcal{J}(p,t_{i},h)$. If $t_{i}^{h} = 0$, then $\pi_{h}(p) = \pi_{h}(p + t_{i})$, and $\mathcal{J}(p,t_{i},h) = \emptyset$.)

Consider the vector $\mathbf{j}(p,t_{i}) := (j_{h}(p,t_{i}))_{h = 1}^{d}$, and write
\begin{displaymath} \mathcal{P} + t_{i} =: \bigcup_{\mathbf{j} \in \{0,\ldots,n\}^{d}} \mathcal{P}_{i\mathbf{j}}, \qquad \mathcal{P}_{i\mathbf{j}} := \{p + t_{i} : p \in \mathcal{P},\, \mathbf{j}(p,t_{i}) = \mathbf{j}\}. \end{displaymath}
\begin{figure}[t]
    \begin{center}
        \begin{overpic}[scale=0.7]{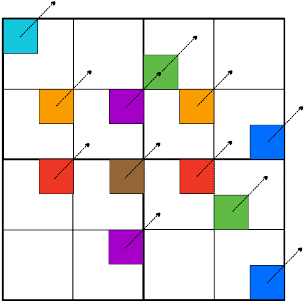}
        \end{overpic}
        \caption{Fix $T := 1$, $n := 3$, $\delta := 2^{-3}$ and $t_{i} := (\delta,\delta)$. The union of the coloured squares is $\mathcal{P} \subset \mathcal{D}_{\delta}$. The colourings indicate in which of the group $\mathcal{P}_{i\mathbf{j}}$ the translated squares $p + t_{i}$ belong to (the family $\mathcal{P} + t_{i}$ is not shown to keep the picture clearer). For example the orange squares both have vector $\mathbf{j}(p,t_{i}) = (2,2)$: the horizontal projections $\pi_{1}(p),\pi_{1}(p + t_{i})$ lie in distinct intervals of $\mathcal{D}_{2^{-2}}(\R)$, but in a common interval of $\mathcal{D}_{2^{-1}}(\R)$, and the same holds for the vertical projections $\pi_{2}(p),\pi_{2}(p + t_{i})$.}
        \label{fig2}
    \end{center}
\end{figure}
The geometric meaning of the groups $\mathcal{P}_{i\mathbf{j}}$ in for $d = 2$ is shown in Figure \ref{fig2}.

\begin{remark} We note that each of the sets $\mathcal{P}_{i\mathbf{j}}$ sits inside a single element of $\mathcal{D}_{1}(\R^{d})$. This element is determined by the $0$-coordinates of the vector $\mathbf{j}$. If $t_{i}^{h} \neq 0$ and $\mathbf{j}_{h} = 0$, for some $1 \leq h \leq d$, then $I^{h}_{0}(p + t_{i}) \neq I_{0}^{h}(0) = [0,1)$ for all $p + t_{i} \in \mathcal{P}_{i\mathbf{j}}$. This means that $\pi_{h}(p + t_{i})$ sits inside a fixed element of $\mathcal{D}_{1}(\R) \, \setminus \, [0,1)$, depending only on $t_{i}^{h} \neq 0$ (and not on $p$).

On the other hand, if $\mathbf{j}_{h} \in \{1,\ldots,n\}$, then $I_{0}^{h}(p + t_{i}) = [0,1)$ for all $p + t_{i} \in \mathcal{P}_{i\mathbf{j}}$, or in other words $\pi_{h}(p + t_{i}) \subset [0,1)$ for all $p + t_{i} \in \mathcal{P}_{i\mathbf{j}}$. \end{remark}

We claim that $\|\mathcal{P}_{i\mathbf{j}}\|_{\infty,\delta} \leq \|\mathcal{P}\|_{\infty,\delta}$ for all $i \in \{1,\ldots,3^{d}\}$ and $\mathbf{j} \in \{0,\ldots,n\}^{d}$ (thus, the lemma is proved by setting $\{\mathcal{P}_{k}\} := \{\mathcal{P}_{i\mathbf{j}}\}$). To see this, fix $i,\mathbf{j}$, and $p + t_{i} \in \mathcal{P}_{i\mathbf{j}}$. We claim that
\begin{equation}\label{form41} \s(\mathcal{P}_{i\mathbf{j}},p + t_{i} \mid \delta) \leq \s(\mathcal{P},p \mid \delta). \end{equation}
To this end, let $1 \leq k \leq n$ be one of the scales counted by $\s(\mathcal{P}_{i\mathbf{j}},p + t_{i} \mid 2^{-nT})$ (since $\mathcal{P}_{i\mathbf{j}}$ sits inside a single unit cube, it has no splitting at coarser scales). In other words, there exists a cube $p' + t_{i} \in \mathcal{P}_{i\mathbf{j}}$,
\begin{equation}\label{form39} Q_{(k - 1)T}(p + t_{i}) = Q_{(k - 1)T}(p' + t_{i}) \quad \text{and} \quad Q_{kT}(p + t_{i}) \neq Q_{kT}(p' + t_{i}). \end{equation} 
We claim that in this case the scales $k$ is also counted by $\s(\mathcal{P},p \mid \delta)$, more precisely
\begin{equation}\label{form43} Q_{(k - 1)T}(p) = Q_{(k - 1)T}(p') \quad \text{and} \quad Q_{kT}(p) \neq Q_{kT}(p'). \end{equation} 
This immediately yields \eqref{form41}, and completes the proof of the lemma.

We start with $Q_{(k - 1)T}(p) = Q_{(k - 1)T}(p')$. Fixing $h \in \{1,\ldots,d\}$, it suffices to show that  
\begin{equation}\label{form42} I_{(k - 1)T}^{h}(p) = I_{(k - 1)T}^{h}(p'). \end{equation}
Since $I := I_{(k - 1)T}^{h}(p + t_{i}) = I_{(k - 1)T}^{h}(p' + t_{i})$ by the first part of \eqref{form39}, we are done if
\begin{displaymath} I_{(k - 1)T}^{h}(p) = I \quad \text{and} \quad I_{(k - 1)T}^{h}(p') = I. \end{displaymath} 
If this does not hold, then one of the following does instead:
\begin{itemize}
\item[(a)] $I^{h}_{(k - 1)T}(p) = I$ and $I^{h}_{(k - 1)T}(p') \neq I$;
\item[(b)] $I^{h}_{(k - 1)T}(p) \neq I$ and $I^{h}_{(k - 1)T}(p') = I$;
\item[(c)] $I^{h}_{(k - 1)T}(p) \neq I$ and $I^{h}_{(k - 1)T}(p') \neq I$.
\end{itemize}
Alternatives (a)-(b) are ruled out by $p + t_{i},p' + t_{i} \in \mathcal{P}_{i\mathbf{j}}$. For example, (a) would say that $k - 1 \notin \mathcal{J}(p,t_{i},h)$ and $k - 1 \in \mathcal{J}(p',t_{i},h)$, implying that $\mathbf{j}(p,t_{i}) \neq \mathbf{j}(p',t_{i})$. 

Finally, consider (c). Note that
\begin{displaymath} I_{(k - 1)T}^{h}(p), I_{(k - 1)T}^{h}(p') \in \mathcal{N}(I). \end{displaymath}
Since both $\pi_{h}(p + t_{i})$ and $\pi_{h}(p' + t_{i})$ intersect $I$ by \eqref{form39}, the intervals $I_{(k - 1)T}^{h}(p),I_{(k - 1)T}^{h}(p')$ must coincide. This yields \eqref{form42}.

We have now proved the first part of \eqref{form43}, and we move to the second part, namely $Q_{kT}(p) \neq Q_{kT}(p')$. Assume to the contrary that $Q_{kT}(p) = Q_{kT}(p')$. Arguing exactly as above, this information can be used to show that also $Q_{kT}(p + t_{i}) = Q_{kT}(p' + t_{i})$. This however contradicts the second part of \eqref{form39}. This completes the proof of \eqref{form43}, and therefore the proof of Lemma \ref{lemma3}. \end{proof}

We can now extend Proposition \ref{prop16} to compact sets:

\begin{cor}\label{cor2} Let $T \geq 1$ and $s > 0$. Let $K \subset [0,1)^{d}$ be compact satisfying $\mathcal{S}^{s,T}_{\infty}(K) > 0$. Then, there exists a probability measure $\mu$ supported on $K$ which is $\sigma$-splitting for all $\sigma \in [0,s)$. More precisely, for $\sigma \in [0,s)$ fixed, $\mu$ is $(\sigma,2^{-T},C)$-splitting for some 
\begin{displaymath} C = \log_{2}(1/\mathcal{S}^{s,T}_{\infty}(K)) + O_{d,s,\sigma}(1). \end{displaymath}
In particular, Theorem \ref{lemma:Frostman} holds.
\end{cor} 

\begin{proof} Abbreviate $S := \mathcal{S}^{s,T}_{\infty}(K) \in (0,1]$. Clearly $\mathcal{S}_{2^{-jT},\infty}^{s,T}(\cup \mathcal{D}_{2^{-jT}}(K)) \geq S$ for every $j \in \N$, so Proposition \ref{prop16} yields a sequence of measures $\nu_{j}$ supported on $\cup \mathcal{D}_{2^{-jT}}(K)$, with $\nu_{j}(\cup \mathcal{D}_{2^{-jT}}(K)) \geq S$, and satisfying for all Borel sets $P \subset [0,1)^{d}$,
\begin{equation}\label{form44} \nu_{j}(P) \leq 2^{\|P\|_{\infty,2^{-iT}} - si}, \qquad 1 \leq i \leq j. \end{equation} 
A limit along a subsequence gives a measure $\nu$ supported on $K$, satisfying $\nu(K) \in [S,1]$.

To prove an analogue of \eqref{form44} for $\nu$, fix $n \in \N$, and a family $\mathcal{P} \subset \mathcal{D}_{2^{-nT}}$. We claim that
\begin{equation}\label{form55} \nu(\cup \mathcal{P}) \leq \liminf_{j \to \infty} \nu_{j}([0,1)^{d} \cap \cup \mathcal{N}(\mathcal{P})). \end{equation} 
Indeed, if $U \supset \cup \mathcal{P}$ is an open set, $\nu(\cup \mathcal{P}) \leq \liminf_{j \to \infty} \nu_{j}(U)$ by \cite[Theorem 1.24]{zbMATH01249699}. Take $U$ such that $\dist(u,\cup \mathcal{P}) \leq \tfrac{1}{2}2^{-nT}$ for all $u \in U$. Now it is easy to check that $[0,1)^{d} \cap U \subset \cup \mathcal{N}(P)$. Since each $\nu_{j}$ gives full measure to $[0,1)^{d}$, this yields 
\begin{displaymath} \nu(\cup \mathcal{P}) \leq \liminf_{j \to \infty} \nu_{j}([0,1)^{d} \cap U) \leq \liminf_{j \to \infty} \nu_{j}([0,1)^{d} \cap \cup \mathcal{N}(P)). \end{displaymath}
Using Lemma \ref{lemma3}, we may contain $\mathcal{N}(\mathcal{P})$ in a union of $N \lesssim_{d} n^{d}$ many families $\mathcal{P}_{k} \subset \mathcal{D}_{2^{-nT}}(\R^{d})$ satisfying $\|\mathcal{P}_{k}\|_{\infty,2^{-nT}} \leq \|\mathcal{P}\|_{\infty,2^{-nT}}$ for all $k \in \{1,\ldots,N\}$. Now, for all $j \in \N$ sufficiently large, we may apply \eqref{form44} to estimate 
\begin{displaymath} \nu_{j}([0,1)^{d} \cap \cup \mathcal{P}_{k}) \leq 2^{\|\mathcal{P}\|_{\infty,2^{-nT}} - sn}, \qquad k \in \{1,\ldots,N\}. \end{displaymath} 
Summing over $k \in \{1,\dots,N\}$,
\begin{displaymath} \nu(\cup \mathcal{P}) \lesssim_{d} n^{d} \cdot 2^{\|\mathcal{P}\|_{\infty,2^{-nT}} - sn} \lesssim_{d,\sigma,s} 2^{\|\mathcal{P}\|_{\infty,2^{-nT}} - \sigma n}. \end{displaymath} 
Now $\mu := \nu(K)^{-1}\nu$ is the desired probability measure. \end{proof}

\subsection{Everywhere $s$-splitting and uniformly perfect sets}\label{s1} In this section we prove Proposition \ref{prop21} and Theorem \ref{thm1}. We start with the former.

\begin{proof}[Proof of Proposition \ref{prop21}] We may assume that $s > 0$. Let $T \geq 1$ and $C > 0$ be such that $K$ is everywhere $(s,2^{-T},C)$-splitting. The sets $P_{j} := \cup \mathcal{D}_{2^{-jT}}(K)$ are also everywhere $(s,2^{-T},C)$-splitting, and moreover finite unions of dyadic cubes. Therefore the obvious measures $\nu_{j}$ on $P_{j}$ are $(s,2^{-T},C)$-splitting by Lemma \ref{prop8}. A limit along a subsequence gives a probability measure $\nu$ supported on $K$. 

We claim that $\nu$ is $\sigma$-splitting for all $\sigma < s$. Consequently $\Sd K \geq s$ by Lemma \ref{lemma5}.

The proof of the $\sigma$-splitting property is the same as the proof of Corollary \ref{cor2}, but let us repeat some details. Fix $n \in \N$, and a family $\mathcal{P} \subset \mathcal{D}_{2^{-nT}}$, and note that
\begin{displaymath} \nu(\cup \mathcal{P}) \leq \liminf_{j \to \infty} \nu_{j}([0,1)^{d} \cap \cup \mathcal{N}(\mathcal{P})), \end{displaymath}
as in \eqref{form55}. Then use Lemma \ref{lemma3} to write $\mathcal{N}(\mathcal{P})$ as a union of the sets $\mathcal{P}_{k} \subset \mathcal{D}_{2^{-nT}}(\R^{d})$, $1 \leq k \leq N$, satisfying $\|\mathcal{P}_{k}\|_{\infty,2^{-nT}} \leq \|\mathcal{P}\|_{\infty,2^{-nT}}$. Now the $(s,2^{-T},C)$-splitting property of $\nu_{j}$ yields
\begin{displaymath} \nu_{j}([0,1)^{d} \cap \cup \mathcal{P}_{k}) \leq 2^{\|\mathcal{P}\|_{\infty,2^{-nT}} - ns + C}, \qquad 1 \leq k \leq N. \end{displaymath} 
Consequently $\nu(\cup \mathcal{P}) \lesssim_{C,d,\sigma,s} 2^{\|\mathcal{P}\|_{\infty,2^{-nT}} - \sigma n}$, which shows that $\nu$ is $\sigma$-splitting.
\end{proof}

We then move towards the proof of Theorem \ref{thm1} concerning compact uniformly perfect sets. Recall the definition of uniform perfectness:

\begin{definition}[Uniformly perfect set] A set $K \subset \R^{d}$ is called \emph{uniformly perfect with constant $\beta > 0$} if $\diam(K) > 0$, and
\begin{displaymath} K \cap B(x,r) \not\subset B(x,\beta r), \qquad x \in K, \, 0 < r \leq \diam(K). \end{displaymath}
\end{definition}

\begin{lemma}\label{lemma6} For every $\beta \in (0,1]$ and $n \in \N$ there exists $\eta = \eta(\beta,n) \in (0,1]$ such that the following holds. Let $K \subset \R^{d}$ be uniformly perfect with constant $\beta > 0$. Then $K \cap B(x,r)$ contains an $(\eta r)$-separated subset of cardinality $\geq n$ for all $x \in K$ and $0 < r \leq \diam(K)$.
\end{lemma}

\begin{proof} Set $x_{1} := x$, and use uniform perfectness to find a second point 
\begin{displaymath} x_{2} \in (K \cap B(x_{1},r/2)) \, \setminus \, B(x_{1},\beta r/2). \end{displaymath}
Now the balls $B(x_{1},\tfrac{1}{8}\beta r)$ and $B(x_{2},\tfrac{1}{8}\beta r)$ are disjoint, and contained in $B(x,r)$. We can then continue producing more points inside these balls. We leave the remaining details to the reader. \end{proof} 

\begin{notation}[Trees and ranks]\label{def:rank} Let $K \subset \R^{d}$, and fix $T \geq 1$. Let $\mathcal{D}$ stand for all $2^{-T}$-adic dyadic cubes (of all generations), and let $\mathcal{D}(K) := \{Q \in \mathcal{D} : Q \cap K \neq \emptyset\}$. A \emph{tree rooted at $\mathbf{Q} \in \mathcal{D}$} is a family $\mathcal{T} \subset \mathcal{D}(\mathbf{Q})$ such that $\mathbf{Q} \in \mathcal{T}$, and if $Q \in \mathcal{T}$, then also $Q' \in \mathcal{T}$ for all $Q' \in \mathcal{D}$ satisfying $Q \subset Q' \subset \mathbf{Q}$.

For $\mathbf{Q} \in \mathcal{D} \, \setminus \, \mathcal{D}(K)$, we define $\mathrm{rank}_{K}(\mathbf{Q}) = -1$. For $\mathbf{Q} \in \mathcal{D}(K)$, we write
\begin{displaymath} \mathrm{rank}(\mathbf{Q}) := \mathrm{rank}_{K}(\mathbf{Q}) \geq r \end{displaymath} 
if the following holds: there exists a tree $\mathcal{T} \subset \mathcal{D}(K \cap \mathbf{Q})$ rooted at $\mathbf{Q}$, such that every cube $Q \in \mathcal{T}$ has at least $2$ children in $\mathcal{T}$ for the first $r$ generations. In symbols, if $\mathbf{Q} \in \mathcal{D}_{2^{-iT}}(\R^{d})$ for some $i \in \Z$, we require that
\begin{displaymath} |\mathcal{D}_{2^{-(j + 1)T}}(Q) \cap \mathcal{T}| \geq 2, \qquad Q \in \mathcal{D}_{2^{-jT}}(\R^{d}) \cap \mathcal{T}, \, j \in \{i,\ldots,i + r - 1\}. \end{displaymath}
Note that for $r = 0$ the requirement is vacuous, so $\mathrm{rank}(\mathbf{Q}) \geq 0$ for all $\mathbf{Q} \in \mathcal{D}(K)$. We finally write $\mathrm{rank}(\mathbf{Q}) = \infty$ if $\mathrm{rank}(\mathbf{Q}) \geq r$ for all $r \geq 0$.
\end{notation}

We now prove that that if $K$ is uniformly perfect, there exist cubes of infinite rank:

\begin{lemma}\label{lemma8} For every $\beta > 0$, $d \geq 1$ there exists $T = T(\beta,d) \geq 1$ such that the following holds. Let $K \subset \R^{d}$ be uniformly perfect with constant $\beta > 0$. Let $x \in K$ and $j \in \N$ be such that $2^{-jT} \leq \diam(K)$. Then there exists 
\begin{displaymath} \mathbf{Q} \in \mathcal{D}_{2^{-jT}}(K \cap B(x,2^{-jT})) \quad \text{with} \quad \mathrm{rank}_{K}(\mathbf{Q}) = \infty. \end{displaymath}  \end{lemma} 

\begin{proof} We start by fixing $T \geq 1$ to be so large that the following holds. Let $\eta = \eta(\beta,2 \cdot 3^{d} + 1) > 0$ be the constant provided by Lemma \ref{lemma6}. Let $T \geq 1$ be so large that
\begin{displaymath} (8d) \cdot 2^{-T} \leq \eta. \end{displaymath}

Abbreviate $B := B(x,2^{-jT})$. Assume, to reach a contradiction, that $\mathrm{rank}(\mathbf{Q}) \leq r_{0} < \infty$ for all $\mathbf{Q} \in \mathcal{D}_{2^{-jT}}(K \cap B)$. We may locate the smallest $r \in \{0,\ldots,r_{0}\}$ for which there exist some $x' \in K$ and $j' \in \N$ with $2^{-j'T} \leq \diam(K)$, and such that every cube $\mathbf{Q}' \in \mathcal{D}_{2^{-j'T}}(K \cap B(x',2^{-j'T}))$ has $\mathrm{rank}(\mathbf{Q}') \leq r$. Note that this smallest value is indeed $\geq 0$, since at least the cube $\mathbf{Q}'$ containing $x'$ has $\mathrm{rank}(\mathbf{Q}) \geq 0$. To simplify notation, we assume that $x' = x$ and $j' = j$.

We will produce a contradiction by finding a point $x' \in K \cap B$ such that every cube $Q \in \mathcal{D}_{2^{-(j + 1)T}}(K \cap B(x',2^{-(j + 1)T}))$ has $\mathrm{rank}(Q) \leq r - 1$.

Let us start by noting that each $\mathbf{Q} \in \mathcal{D}_{2^{-jT}}(K \cap B)$ can have at most one child $Q \in \mathcal{D}_{2^{-(j + 1)T}}(K \cap \mathbf{Q})$ with $\mathrm{rank}(Q) \geq r$. Otherwise combining the subtrees $\mathcal{T}_{Q} \subset \mathcal{D}(K \cap Q)$ into a single tree $\mathcal{T} \subset \mathcal{D}(K \cap \mathbf{Q})$ rooted at $\mathbf{Q}$ would yield $\mathrm{rank}(\mathbf{Q}) \geq r + 1$. Let $Q_{1},\ldots,Q_{M}$ be an enumeration of these "high rank" children, combined over all $\mathbf{Q} \in \mathcal{D}_{2^{-jT}}(K \cap B)$. Thus $M \leq 2|\mathcal{D}_{2^{-jT}}(B)| \leq 2 \cdot 3^{d}$.

We now claim that there exists a point $x' \in B \cap K$ such that
\begin{equation}\label{form48} \mathcal{D}_{2^{-(j + 1)T}}(K \cap B(x',2^{-(j + 1)T})) \subset \bigcup_{\mathbf{Q} \in \mathcal{D}_{2^{-jT}}(K \cap B)} \mathcal{D}_{2^{-(j + 1)T}}(K \cap \mathbf{Q}), \end{equation}
but none of the cubes $Q_{1},\ldots,Q_{M}$ intersect $K \cap B(x',2^{-(j + 1)T})$. This implies that all the cubes $Q \in \mathcal{D}_{2^{-(j + 1)T}}(K \cap B(x',2^{-(j + 1)T}))$ have $\mathrm{rank}(Q) \leq r - 1$, as desired.

To prove this claim, use Lemma \ref{lemma6} to produce a $(4d) \cdot 2^{-(j + 1)T}$-separated set
\begin{displaymath} \{x_{1},\ldots,x_{2 \cdot 3^{d} + 1}\} \subset K \cap B(x,\tfrac{1}{2} \cdot 2^{-jT}). \end{displaymath}
Now, each $Q \in \mathcal{D}_{2^{-(j + 1)T}}(K \cap B(x_{i},2^{-(j + 1)T}))$, with $1 \leq i \leq 2 \cdot 3^{d} + 1$, intersects $K \cap B$, and is therefore among the cubes on the right of \eqref{form48}.

Further, each of the cubes $Q_{1},\ldots,Q_{M}$ can meet at most one ball $B(x_{i},2^{-(j + 1)T})$ due to the $(4d) \cdot 2^{-(j + 1)T}$-separation of the points $x_{i}$. Since $M < 2 \cdot 3^{d} + 1$, there exists $x' = x_{i}$ such that none of the cubes $Q_{1},\ldots,Q_{M}$ meet $B(x',2^{-(j + 1)T})$. This is what we claimed, so the proof is complete. \end{proof}

We then complete the proof of Theorem \ref{thm1}:

\begin{proof}[Proof of Theorem \ref{thm1}] Let $K \subset \R^{d}$ be compact and uniformly perfect. The claim is that $\Sd K = 1$. By the dilation and translation invariance of splitting dimension (Theorem \ref{thm2}), there is no loss of generality in assuming that $K \subset [0,1)^{d}$.

Use Lemma \ref{lemma8} to find a cube $\mathbf{Q} \in \mathcal{D}_{2^{-iT}}(K)$ with $\mathrm{rank}(\mathbf{Q}) = \infty$. Thus, for each $r \geq 0$, there exists a tree $\mathcal{T}_{r} \subset \mathcal{D}(K \cap \mathbf{Q})$ such that every cube $Q \in \mathcal{T}_{r}$ has at least $2$ children in $\mathcal{T}_{r}$ for the first $r$ generations. 

Now the union of $\mathcal{P}_{r} := \mathcal{D}_{2^{-(i + r)T}} \cap \mathcal{T}_{r}$ is a uniformly $(1,2^{-T},i)$-splitting set. By Lemma \ref{prop8}, the obvious measure $\nu_{r}$ on $\cup \mathcal{P}_{r}$ is $(1,2^{-T},i)$-splitting. Taking a weak limit $\nu$ of the measures $\nu_{r}$ produces a probability measure on $K$ which is $\sigma$-splitting for all $\sigma < 1$, following the proof of Proposition \ref{prop21}. Therefore $\Sd K = 1$. \end{proof}

 \section{Splitting uniformity and the splitting function}\label{s:splittingFunction}
 
  \subsection{Uniform sets} We start by recalling the "classical" notion of uniform sets, which has been useful in recent progress on $\delta$-discretised incidence geometry, e.g. \cite{MR5057673,2023arXiv230808819R}. The notion has likely been invented many times, but its efficient use in $\delta$-discretised incidence geometry problems started with the works of Keleti and Shmerkin \cite{MR4034924} and Shmerkin \cite{MR4634691}.

\begin{definition}[Uniform sets]\label{def:uniformSets} Fix $U \in \N$ and $n \in \N$. A set $P \subset [0,1)^{d}$ is called \emph{$\{2^{-jU}\}_{j = 1}^{n}$-uniform} if there exists a sequence $\{N_{j}\}_{j = 1}^{n}$ (the \emph{branching numbers}) such that $N_{j} \in 2^{\N} \cup \{1\}$, and $|P \cap Q|_{2^{-jU}} = N_{j}$ for all $j \in \{1,\ldots,n\}$ and all $Q \in \mathcal{D}_{2^{-(j - 1)U}}(P)$. The family of all $\{2^{-jU}\}_{j = 1}^{n}$-uniform subsets of $[0,1)^{d}$ will be denoted $\mathcal{U}(n,U)$.
\end{definition}  

\begin{remark} If $\emptyset \neq P \in \mathcal{U}(n,T)$, then for all $x \in P$,
\begin{displaymath} \s_{2^{-T}}(P,x \mid 2^{-mT}) = |\{1 \leq j \leq m : N_{j} \geq 2\}|, \qquad m \in \{1,\ldots,n\}. \end{displaymath} 
In particular $\|P\|_{\infty,2^{-mT}} = |\{1 \leq j \leq m : N_{j} \geq 2\}|$ for all $m \in \{1,\ldots,n\}$.
\end{remark}

We next confirm that if $P \in \mathcal{U}(n,T)$, and $\delta = 2^{-nT}$, then $\|P\|_{\delta} = \|P\|_{\infty,\delta}$. The left hand side is the splitting number of $P$, as in Definition \ref{def:splittingScales}.  Proposition \ref{prop4} is mainly a consistency check for Definition \ref{def:splittingScales}, it will not literally be needed in the sequel.
\begin{proposition}\label{prop4} Fix $T \in \N$. Let $P \in \mathcal{U}(n,T)$, write $\delta := 2^{-nT}$. Then,
\begin{displaymath} \|P\|^{2^{-T}}_{\delta} = \|P\|^{2^{-T}}_{\infty,\delta} = |\{1 \leq j \leq n : N_{j} \geq 2\}|. \end{displaymath}
\end{proposition}

Recall the notion of the obvious measure from Definition \ref{def:obviousMeasure}, as well as formula \eqref{form22}.

\begin{proof}[Proof of Proposition \ref{prop4}] The inequality $\|P\|_{\delta} \leq \|P\|_{\infty,\delta}$ follows from \eqref{form8}, so it remains to show that $\|P\|_{\delta} \geq \|P\|_{\infty,\delta}$. To do this, we need to show that $\s := \|P\|_{\infty,\delta}$ is admissible in \eqref{form1}. Let $\mu := \mu_{P}$ be the uniform measure on $\cup \mathcal{D}_{\delta}(P)$. Thus $\mu(p) = (N_{1}\cdots N_{n})^{-1}$ for all $p \in \mathcal{D}_{\delta}(P)$. Then $\mu$ is also the obvious measure on $\cup \mathcal{D}_{\delta}(P)$ thanks to $\{2^{-jT}\}_{j = 1}^{n}$-uniformity.

Let $P' \subset [0,1)^{d}$ be a Borel set. Our task is to show that
\begin{equation}\label{form2} \mu(P') \leq 2^{\|P'\|_{\infty,\delta} - \|P\|_{\infty,\delta}}. \end{equation} 
We may assume that $P' \subset \cup \mathcal{D}_{\delta}(P)$ (otherwise replace $P'$ by $P'' := P' \cap (\cup \mathcal{D}_{\delta}(P))$, and observe that $\mu(P') = \mu(P'')$ and $\|P''\|_{\infty,\delta} \leq \|P'\|_{\infty,\delta}$.

If $P' = \emptyset$, there is nothing to prove. Otherwise, let $\mu'$ be the obvious measure on $\cup \mathcal{D}_{\delta}(P')$. By the formula \eqref{form22},
\begin{displaymath} \frac{\mu(p)}{\mu'(p)} \leq \prod_{j = 0}^{n - 1} \frac{N(Q_{jT}(p))}{N_{j + 1}}, \qquad p \in \mathcal{D}_{\delta}(P'). \end{displaymath}
From the definition of $\|P'\|_{\infty,\delta}$, there are at most $\|P'\|_{\infty,\delta}$ indices "$j$" in the product above for which $N(Q_{jT}(p)) \geq 2$. On the other hand there are precisely $\|P\|_{\infty,\delta}$ indices "$j$" for which $N_{j + 1} \geq 2$. Thus, there are at least
\begin{displaymath} \|P\|_{\infty,\delta} - \|P'\|_{\infty,\delta} \end{displaymath}
indices such that $N_{j + 1} \geq 2$ and $N(Q_{jT}(p)) = 1$. Clearly $N(Q_{jT}(p))/N_{j + 1} \leq \tfrac{1}{2}$ for each of these indices "$j$", and on the other hand $N(Q_{jT}(p))/N_{j + 1} \leq 1$ for all indices "$j$". This leads to
\begin{displaymath} \mu(p) \leq 2^{\|P'\|_{\infty,\delta} - \|P\|_{\infty,\delta}}\mu'(p), \qquad p \in \mathcal{D}_{\delta}(P'). \end{displaymath}
Now \eqref{form2} follows by summing over $p \in \mathcal{D}_{\delta}(P')$. \end{proof}

 \subsection{Splitting uniform measures} We now define a variant of "uniform sets" where the uniformity does not concern covering numbers, but rather splitting numbers. 
    
 \begin{definition}[$\{2^{-iU}\}_{i = 1}^{m}$-splitting uniform measure]\label{def:splittingUniformSet} Fix $\ell,T,U \in \N$ with $U = \ell T$, and $m \in \N$. A probability measure $\mu$ on $[0,1)^{d}$ is called \emph{$\{2^{-iU}\}_{i = 1}^{m}$-splitting uniform} if there exists a sequence $\{B_{i}\}_{i = 1}^{m} \subset \{0,\ldots,\ell\}^{m}$ (the \emph{splitting numbers}) such that
 \begin{displaymath} \|\mu^{Q}\|^{2^{-T}}_{2^{-U}} = B_{i}, \qquad Q \in \mathcal{D}_{2^{-(i - 1)U}}(\mu), \, 1 \leq i \leq m. \end{displaymath}
 Here $\mu^{Q} = \mu(Q)^{-1}S_{Q}(\mu|_{Q})$, and the quantity on the left is as in Definition \ref{def:splittingScales}.
 
 A set $\emptyset \neq P \subset [0,1)^{d}$ is called $\{2^{-iU}\}_{i = 1}^{m}$-splitting uniform if the uniform measure on $\cup \mathcal{D}_{2^{-mU}}(P)$ is $\{2^{-iU}\}_{i = 1}^{m}$-splitting uniform. The family of all $\{2^{-jU}\}_{i = 1}^{m}$-splitting uniform sets will be denoted $\mathcal{S}(m,U)$. \end{definition}
 
 \begin{remark}  The notion of $\{2^{-iU}\}_{i = 1}^{m}$-splitting uniformity depends on $T$, so it would be more accurate to write "$\{2^{-iU} \mid 2^{-T}\}_{i = 1}^{m}$-splitting uniformity". We will always make sure that the constant $T$ is clear from context. \end{remark} 
 
 \begin{remark}\label{rem2} For a set $P \subset [0,1)^{d}$, there are two natural but non-equivalent ways to define $\{2^{-iU}\}_{i = 1}^{m}$-splitting uniformity. One is given by Definition \ref{def:splittingUniformSet}. The other one is the following. We could say that a set $P \subset [0,1)^{d}$ is $\{2^{-iU}\}_{i = 1}^{m}$-splitting uniform if there exists a sequence $\{B_{i}\}_{i = 1}^{m}$ such that
 \begin{equation}\label{form10} \|S_{Q}(P \cap Q)\|_{2^{-U}} = B_{i}, \qquad Q \in \mathcal{D}_{2^{-(i - 1)U}}(P), \, 1 \leq i \leq m. \end{equation}
 In \eqref{form10}, the number $\|S_{Q}(P \cap Q)\|_{2^{-U}}$ equals the splitting number of the uniform measure $\tilde{\mu}^{Q}$ on $\cup \mathcal{D}_{2^{-U}}(S_{Q}(P \cap Q))$. In particular, this definition is independent of how $P$ is distributed inside the cubes $\mathcal{D}_{2^{-iU}}(P)$.
 
 In Definition \ref{def:splittingUniformSet}, we first define $\mu = \mu_{P}$ to be the uniform measure on $\cup \mathcal{D}_{2^{-mU}}(P)$, and then $B_{i}$ is the splitting number of $\mu^{Q} = \mu(Q)^{-1}S_{Q}(\mu|_{Q})$ between scales $1$ and $2^{-U}$. This definition is, in contrast, influenced by how $P$ is distributed inside the cubes $\mathcal{D}_{2^{-iU}}(P)$.
 
The two definitions coincide in all cases relevant to us, namely when $P$ is $\{2^{-iU}\}_{i = 1}^{m}$-uniform in the sense of Definition \ref{def:uniformSets}. If this holds, then the values of the measures $\mu^{Q}$ and $\tilde{\mu}^{Q}$ coincide on dyadic cubes of side-length $2^{-U}$, so in particular $\|\mu^{Q}\|_{2^{-U}} = \|\tilde{\mu}^{Q}\|_{2^{-U}}$ for all $Q \in \mathcal{D}_{2^{-(i - 1)U}}(P)$ and $1 \leq i \leq m$.
   \end{remark} 
 
 \begin{remark} A $\{2^{-jT}\}_{j = 1}^{n}$-uniform set is easily seen to be $\{2^{-jT}\}_{j = 1}^{n}$-splitting uniform. However, if $U = \ell T$ for $\ell \geq 2$, then a $\{2^{-iU}\}_{i = 1}^{m}$-uniform set need not be $\{2^{-iU}\}_{i = 1}^{m}$-splitting uniform. This is because cardinality and splitting number are incomparable: even if every $Q \in \mathcal{D}_{2^{-(i - 1)U}}(P)$ has the same number of descendants in $\mathcal{D}_{2^{-iU}}(P \cap Q)$, the descendants inside one $Q$ may e.g. be organised in an "Ahlfors-regular configuration" and in some other $Q'$ in a "full branching / no branching" configuration. \end{remark} 
 
 We next record a lemma which allows us to extract large subsets which are simultaneously uniform and splitting uniform.
 
 \begin{notation} Let $\ell,m,T,U \in \N$ with $U = \ell T$. We write 
 \begin{displaymath} \mathcal{SU}(m,U) := \mathcal{S}(m,U) \cap \mathcal{U}(m,U) \end{displaymath}
 for subsets of $[0,1)^{d}$ which are simultaneously $\{2^{-iU}\}_{i = 1}^{m}$-splitting uniform (relative to $2^{-T}$) and $\{2^{-iU}\}_{i = 1}^{m}$-uniform (in the sense of Definition \ref{def:uniformSets}).   \end{notation}
 
 \begin{lemma} \label{l:uniformization}
Let $\emptyset \neq P\subset [0,1)^{d}$, $\ell,m,T,U \in \N$ with $U = \ell T$, and $\delta := 2^{-mU}$. Then, there exists $P' \in \mathcal{SU}(m,U)$ such that $P' \subset P$, and
\begin{displaymath}
|P'|_\delta \ge  \left[(2dU)(\ell + 1)\right]^{-m} |P|_\delta.
\end{displaymath}
In particular, if $\epsilon > 0$ and $U^{-1}\log_{2} [(2dU)(1 + U)] \leq \epsilon$, then $|P'|_{\delta} \geq \delta^{\epsilon}|P|_{\delta}$.
\end{lemma}

\begin{proof} The proof is the same "bottom to top pruning" argument as in the analogous lemma for finding $\{2^{-jU}\}_{j = 1}^{m}$-uniform subsets in the sense of Definition \ref{def:uniformSets}, see \cite[Lemma 3.6]{Sh}, but let us repeat the details.

Write $P_{m}' := P$, and assume that $P_{k}'$ has already been defined for some $0 \leq k \leq m$. If $0 \leq k \leq m - 1$, we assume inductively that both
\begin{equation}\label{form11} Q \mapsto |P_{k}' \cap Q|_{2^{-(i + 1)U}} =: N_{i + 1} \end{equation}
and
\begin{equation}\label{form12} Q \mapsto \|S_{Q}(P_{k}' \cap Q)\|_{2^{-U}} = B_{i + 1} \end{equation}
are constant on $\mathcal{D}_{2^{-iU}}(P_{k}')$ for all $i \in \{k,\ldots,m - 1\}$. Furthermore, we assume inductively that $|P_{k}'|_{\delta} \geq [(2dU)(1 + \ell)]^{k - m}|P|_{\delta}$. 

We mention here something related to Remark \ref{rem2}: the uniformity of $P_{k}'$ at scales below $2^{-kU}$ (as in \eqref{form11}) guarantees that the splitting number $\|S_{Q}(P_{k}' \cap Q)\|_{2^{-U}}$ in \eqref{form12} equals the splitting number $\|\mu_{k}^{Q}\|_{2^{-U}}$, where $\mu_{k}$ is the uniform measure on $\cup \mathcal{D}_{\delta}(P_{k}')$.

 If $k = 0$, we take $P' := P_{k}'$, and the proof is complete. If $k \geq 1$, we will prune $P_{k}'$ into $P_{k - 1}'$ in two steps, first ensuring the "classical" uniformity \eqref{form11}, and finally the splitting uniformity \eqref{form12}. To begin with \eqref{form11}, write $\mathcal{Q}_{k - 1} := \mathcal{D}_{2^{-(k - 1)U}}(P_{k}')$, and note that
 \begin{displaymath} \mathcal{Q}_{k - 1} \subset \bigcup_{t = 0}^{dU - 1} \mathcal{Q}_{k - 1}^{t}, \end{displaymath}
 where 
 \begin{displaymath} \mathcal{Q}_{k - 1}^{t} := \{Q \in \mathcal{Q}_{k - 1} : |P_{k}' \cap Q|_{2^{-kU}} \in [2^{t},2^{t + 1}]\}. \end{displaymath} 
 Consequently, there exists $t \in \{0,\ldots,dU - 1\}$ such that
 \begin{displaymath} |P_{k}' \cap (\cup \mathcal{Q}_{k - 1}^{t})|_{\delta} \geq (dU)^{-1}|P_{k}'|_{\delta}. \end{displaymath}
 Fix this "$t$", and write $N_{k} := 2^{t}$. For each $Q \in \mathcal{Q}_{k - 1}^{t}$, find a family of exactly $N_{k}$ cubes in $\mathcal{D}_{2^{-kU}}(P_{k}' \cap Q)$. Declare that $P_{k - 1}'' \cap Q$ consists of all the points of $P_{k}'$ contained in one those cubes. Finally define $P_{k - 1}''$ by taking the union over $P_{k - 1}'' \cap Q$ for $Q \in \mathcal{Q}_{k - 1}^{t}$.
 
 With this definition, $P_{k - 1}''$ satisfies \eqref{form11}, and moreover 
 \begin{displaymath} |P_{k - 1}''|_{\delta} \geq (2dU)^{-1}|P_{k}'|_{\delta} \geq (2dU)^{(k - 1) - m}(1 + \ell)^{k - m}|P|_{\delta}. \end{displaymath}
 
 It remains to take care of the splitting uniformity \eqref{form12}. We recycle notation by (re-)defining $\mathcal{Q}_{k - 1} := \mathcal{D}_{2^{-(k - 1)U}}(P_{k - 1}'')$. Then we note that
\begin{displaymath} \mathcal{Q}_{k - 1} \subset \bigcup_{B = 0}^{\ell} \mathcal{Q}_{k - 1}^{B}, \end{displaymath}
where $\mathcal{Q}_{k - 1}^{B} = \{Q \in \mathcal{D}_{2^{-(k - 1)U}}(P_{k}'') : \|S_{Q}(P_{k - 1}'' \cap Q))\|_{2^{-U}} = B\}$. We define
\begin{displaymath} P_{k - 1}' := P_{k - 1}'' \cap \left( \cup \mathcal{Q}_{k - 1}^{B_{k}} \right), \end{displaymath}
where $B_{k} \in \{0,\ldots,\ell\}$ is such that 
\begin{displaymath} |P_{k - 1}'|_{\delta} \geq (1 + \ell)^{-1}|P_{k - 1}''|_{\delta} \geq \left[(2dU)(1 + \ell)\right]^{(k - 1) - m}|P|_{\delta}. \end{displaymath} 
Now $P_{k - 1}'$ satisfies the inductive hypotheses. In particular, pruning $P_{k}''$ to $P_{k - 1}'$ did not alter the splitting numbers at scales strictly finer than $2^{-(k - 1)U}$: 
\begin{displaymath} \|S_{Q}(P_{k - 1}' \cap Q)\|_{2^{-U}} = \|S_{Q}(P_{k}' \cap Q))\|_{2^{-U}} = B_{i + 1}  \end{displaymath} 
for $Q \in \mathcal{D}_{2^{-iU}}(P_{k - 1}')$ and $i \in \{k,\ldots,m - 1\}$. This is simply because $P_{k - 1}' \cap Q = P_{k}' \cap Q$ for all the cubes $Q$ appearing in the display above. \end{proof} 

\subsection{Weighted splitting number} In this section we introduce a variant of the splitting number in Definition \ref{def:splittingScales}. This variant is roughly comparable with the original quantity (Lemma \ref{lemma2}), but perhaps less intuitive. However, it enjoys a particularly neat connection between "local values" and "global values" (Proposition \ref{prop6}). This makes it a useful technical tool in the "analysis of splitting functions" in Section \ref{s:splittingFunctionAnalysis}.

\begin{definition}[Weighted splitting number] Let $T \in \N$, $n \geq 0$, and $\delta = 2^{-nT}$. Let $\mu$ be a probability measure on $[0,1)^{d}$. For a Borel set $P \subset [0,1)^{d}$, we define the \emph{splitting integral}
\begin{equation}\label{def:splittingIntegral} \mathcal{E}(P,\mu \mid \delta) := \mathcal{E}_{2^{-T}}(P,\mu \mid \delta) := \int_{P} 2^{-\s_{2^{-T}}(P,x \mid \delta)} \, d\mu(x), \end{equation} 
where the pointwise splitting number $\s_{2^{-T}}(P,x \mid \delta)$ is defined in \eqref{form15}. Then, we let 
\begin{displaymath} \mathcal{E}(\mu \mid \delta) := \sup_{P \subset [0,1)^{d}} \mathcal{E}(P,\mu \mid \delta), \end{displaymath}
where the "$\sup$" runs over Borel $P$. Finally $\|\mu\|_{\delta}^{w} := \max\{\mathfrak{s} \in \N \cup \{0\} : \mathcal{E}_{2^{-T}}(\mu \mid \delta) \leq 2^{-\mathfrak{s}}\}$.
\end{definition} 

\begin{remark} In Definition \ref{def:splittingScales}, the counterparts of $\mathcal{E}(P,\mu \mid \delta)$ and $\mathcal{E}(\mu \mid \delta)$ are
\begin{displaymath} \mathcal{E}_{\infty}(P,\mu \mid \delta) := \mu(P)2^{-\|P\|_{\infty,\delta}} \quad \text{and} \quad \mathcal{E}_{\infty}(\mu \mid \delta) := \sup_{P \subset [0,1)^{d}} \mathcal{E}_{\infty}(P,\mu \mid \delta), \end{displaymath}  
where again the "$\sup$" runs over Borel sets $P$. With this notation, we can express $\|\mu\|_{\delta} = \max\{\s \in \N \cup \{0\} : \mathcal{E}_{\infty}(\mu \mid \delta) \leq 2^{-\s}\}$. \end{remark}

\begin{remark} We record for future reference that, for all $\delta = 2^{-nT}$,
\begin{equation}\label{form26} \|\mu\|_{\delta} \leq -\log_{2} \mathcal{E}_{\infty}(\mu \mid \delta) \leq \|\mu\|_{\delta} + 1 \quad \text{and} \quad \|\mu\|_{\delta}^{w} \leq -\log_{2} \mathcal{E}(\mu \mid \delta) \leq \|\mu\|_{\delta}^{w} + 1. \end{equation} 
These inequalities are just rearrangements of $2^{-\|\mu\|_{\delta} - 1} \leq \mathcal{E}_{\infty}(\mu \mid \delta) \leq 2^{-\|\mu\|_{\delta}}$ etc. \end{remark} 

We then compare $\|\mu\|_{\delta}$ with $\|\mu\|_{\delta}^{w}$:
\begin{lemma}\label{lemma2} Write $\delta = 2^{-nT}$, let $\mu$ be a probability measure on $[0,1)^{d}$. Then,
\begin{equation}\label{form16} \mathcal{E}_{\infty}(\mu \mid \delta) \leq \mathcal{E}(\mu \mid \delta) \leq (1 + n)\mathcal{E}_{\infty}(\mu \mid \delta). \end{equation}
Consequently,
\begin{displaymath} \|\mu\|_{\delta} - \ceil{\log_{2}(1 + n)} \leq \|\mu\|_{\delta}^{w} \leq \|\mu\|_{\delta}. \end{displaymath} 
\end{lemma}

\begin{proof} The first inequality is straightforward: for every Borel set $P \subset [0,1)^{d}$, it holds
\begin{displaymath} \mathcal{E}_{\infty}(P,\mu \mid \delta) = \mu(P)2^{-\|P\|_{\infty,\delta}} \leq \int_{P} 2^{-\s(P,x \mid \delta)} \, d\mu(x) = \mathcal{E}(P,\mu \mid \delta).  \end{displaymath} 
To prove the second inequality in \eqref{form16}, fix a Borel set $P \subset [0,1)^{d}$, $0 \leq j \leq n$, and write $P_{j} := \{x \in P : \s(P,x \mid \delta) = j\}$. With this notation
\begin{displaymath} \mathcal{E}(P,\mu \mid \delta) = \sum_{j = 0}^{n} \int_{P_{j}} 2^{-\s(P,x \mid \delta)} \, d\mu(x) = \sum_{j = 0}^{n} 2^{-j} \mu(P_{j}). \end{displaymath} 
Noting that $\|P_{j}\|_{\infty,\delta} \leq j$, we have 
\begin{displaymath} 2^{-j}\mu(P_{j}) \leq 2^{-\|P_{j}\|_{\infty,\delta}}\mu(P_{j}) \leq \mathcal{E}_{\infty}(P_{j},\mu \mid \delta) \leq \mathcal{E}_{\infty}(\mu \mid \delta). \end{displaymath} 
Therefore $\mathcal{E}(P,\mu \mid \delta) \leq (n + 1)\mathcal{E}_{\infty}(\mu\mid \delta)$, and \eqref{form16} follows by taking a supremum over $P \subset [0,1)^{d}$. \end{proof} 

We then record the "local-to-global" comparison principle for the quantity $\mathcal{E}(\mu \mid \delta)$. 

\begin{proposition}\label{prop6} Let $\ell,T,U \in \N$ with $U = \ell T$, and let $\delta = 2^{-mU} = 2^{-\ell m T}$. Let $\mu$ be a probability measure on $[0,1)^{d}$. Assume that for each $1 \leq i \leq m$ there exist constants $0 \leq a_{i} \leq b_{i} < \infty$ such that
\begin{displaymath} \mathcal{E}(\mu^{Q} \mid 2^{-U}) \in [a_{i},b_{i}], \qquad Q \in \mathcal{D}_{2^{-(i - 1)U}}(\mu). \end{displaymath}
Here $\mu^{Q} := \mu(Q)^{-1}S_{Q}(\mu|_{Q})$. Then,
\begin{equation}\label{form20} \prod_{i = 1}^{m} a_{i} \leq \mathcal{E}(\mu \mid \delta) \leq \prod_{i = 1}^{m} b_{i}.  \end{equation}   \end{proposition}

\begin{proof} We start by setting up some notation. Abbreviate $\mathcal{Q} := \mathcal{D}_{2^{-U}}(\mu)$. For an arbitrary set $\mathcal{F} \subset \mathcal{Q}$, we write
\begin{displaymath} \s(\mathcal{F},Q) := \s(\cup \mathcal{F},x \mid 2^{-U}), \qquad x \in Q \in \mathcal{F}.  \end{displaymath} 
This is the number of splitting scales in $\mathcal{F}$ "above" the cube $Q$.

We first aim for the following recursive formula for $\mathcal{E}(\mu \mid \delta)$:
\begin{equation}\label{form17} \mathcal{E}(\mu \mid \delta) = \max_{\mathcal{F} \subset \mathcal{Q}} \sum_{Q \in \mathcal{F}} \mu(Q) \cdot 2^{-\s(\mathcal{F},Q)} \mathcal{E}(\mu^{Q} \mid 2^{U}\delta). \end{equation}
To prove this, fix a Borel set $P \subset [0,1)^{d}$, and write
\begin{displaymath} \mathcal{E}(P,\mu \mid \delta) = \int_{P} 2^{-\s(P,x \mid \delta)} \, d\mu(x). \end{displaymath} 
The integral can only increase if we replace $P$ by $P' := \cup \{p \in \mathcal{D}_{\delta}(\mu) : p \cap P \neq \emptyset\}$, since (a) replacing $P$ by $P'$ in the domain of integration possibly increases the integral, and (b) $\s(P',x \mid \delta) \leq \s(P,x \mid \delta)$ for all $x \in P'$ (the inequality may be strict if $P$ meets $\delta$-cubes with zero $\mu$-mass). We replace $P$ by $P'$ without changing notation: this ensures that if $x \in P$, then all dyadic ancestors of $x$ have positive $\mu$-mass.

Write $\mathcal{F} := \{Q \in \mathcal{Q} : Q \cap P \neq \emptyset\}$, and decompose
\begin{displaymath} \mathcal{E}(P,\mu \mid \delta) = \sum_{Q \in \mathcal{F}} \int_{Q \cap P} 2^{-\s(P,x \mid \delta)} \, d\mu(x) = \sum_{Q \in \mathcal{F}} \mu(Q) \int_{S_{Q}(Q \cap P)} 2^{-\s(P,S_{Q}^{-1}(y) \mid \delta)} \, d\mu^{Q}(y). \end{displaymath} 
Finally, note that for $x \in Q$, it holds
\begin{equation}\label{form18} \s(P,x \mid \delta) = \s(\mathcal{F},Q) + \s(S_{Q}(Q \cap P),S_{Q}(x) \mid 2^{U}\delta). \end{equation} 
Therefore 
\begin{align*} \mathcal{E}(P,\mu \mid \delta) & = \sum_{Q \in \mathcal{F}} \mu(Q) 2^{-\s(\mathcal{F},Q)}\int_{S_{Q}(Q \cap P)} 2^{-\s(S_{Q}(P \cap Q),y \mid 2^{U}\delta)} \, d\mu^{Q}(y)\\
& = \sum_{Q \in \mathcal{F}} \mu(Q)2^{-\s(\mathcal{F},Q)} \mathcal{E}(S_{Q}(P \cap Q),\mu^{Q} \mid 2^{U}\delta)\\
& \leq \sum_{Q \in \mathcal{F}} \mu(Q)2^{-\s(\mathcal{F},Q)} \mathcal{E}(\mu^{Q} \mid 2^{U}\delta). \end{align*}
Taking the $\sup$ over $P \subset [0,1)^{d}$ completes the proof of the inequality "$\leq$" in \eqref{form17}.

The proof of "$\geq$" is similar. Fix $\mathcal{F} \subset \mathcal{Q}$. For each $Q \in \mathcal{F}$, choose also arbitrarily a Borel set $P_{Q} \subset [0,1)^{d}$. Our task is to show that
\begin{displaymath} \sum_{Q \in \mathcal{F}} \mu(Q) \cdot 2^{-\s(\mathcal{F},Q)} \int_{P_{Q}} 2^{-\s(P_{Q},x \mid 2^{U}\delta)} \, d\mu^{Q}(x) \leq \mathcal{E}(\mu \mid \delta). \end{displaymath}
We assume with no loss of generality that each $P_{Q}$ is non-empty. Define $P := \bigcup_{Q \in \mathcal{F}} S_{Q}^{-1}(P_{Q})$. We then have the following analogue of \eqref{form18}:
\begin{displaymath} \s(P,x \mid \delta) = \s(\mathcal{F},Q) + \s(P_{Q},S_{Q}(x) \mid 2^{U}\delta), \qquad x \in P \cap Q, \, Q \in \mathcal{F}.  \end{displaymath} 
This formula yields
\begin{displaymath} \mu(Q) \cdot 2^{-\s(\mathcal{F},Q)} \int_{P_{Q}} 2^{-\s(P_{Q},x \mid 2^{U}\delta)} \, d\mu^{Q}(x) = \int_{P \cap Q} 2^{-\s(P,y \mid \delta)} \, d\mu(y), \quad Q \in \mathcal{F}, \end{displaymath}
and summing over $Q \in \mathcal{F}$ yields
\begin{displaymath} \sum_{Q \in \mathcal{F}} \mu(Q) \cdot 2^{-\s(\mathcal{F},Q)} \int_{P_{Q}} 2^{-\s(P_{Q},x \mid 2^{U}\delta)} \, d\mu^{Q}(x) \leq \mathcal{E}(P,\mu \mid \delta) \leq \mathcal{E}(\mu \mid \delta). \end{displaymath} 
This completes the proof of \eqref{form17}.

We then complete the proof of \eqref{form20} by induction on "$m$". The case $m = 1$ is clear, because then $\delta = 2^{-U}$, and $\mathcal{E}(\mu \mid 2^{-U}) \in [a_{1},b_{1}]$ by hypothesis.

Assume now that \eqref{form20} has already been proved for "$m - 1$". Let us first prove the upper bound "$\leq$". Let $\mathcal{F} \subset \mathcal{Q}$ be the family which attains the maximum in \eqref{form17}. We also apply the inductive hypothesis to deduce that
\begin{displaymath}  \mathcal{E}(\mu^{Q} \mid 2^{U}\delta) \leq \prod_{i = 2}^{m} b_{i}, \qquad Q \in \mathcal{F}. \end{displaymath}
These observations lead to
\begin{displaymath} \mathcal{E}(\mu \mid \delta) \leq \prod_{i = 2}^{m} b_{i} \sum_{Q \in \mathcal{F}} \mu(Q)2^{-\s(\mathcal{F},Q)}. \end{displaymath}
It remains to observe that
\begin{displaymath} \sum_{Q \in \mathcal{F}} \mu(Q)2^{-\s(\mathcal{F},Q)} = \mathcal{E}(\cup \mathcal{F},\mu \mid 2^{-U}) \leq \mathcal{E}(\mu \mid 2^{-U}) \leq b_{1}. \end{displaymath}
To prove "$\geq$", let instead $\mathcal{F} \subset \mathcal{Q}$ be a family such that
\begin{displaymath} a_{1} \leq \mathcal{E}(\mu \mid 2^{-U}) = \mathcal{E}(\cup \mathcal{F},\mu \mid 2^{-U}). \end{displaymath}
Now \eqref{form17} applied to this "$\mathcal{F}$", and induction, shows that
\begin{displaymath} \mathcal{E}(\mu \mid \delta) \geq \prod_{i = 2}^{m} a_{i} \sum_{Q \in \mathcal{F}} \mu(Q)2^{-\s(\mathcal{F},Q)} = \prod_{i = 2}^{m} a_{i} \cdot \mathcal{E}(\cup \mathcal{F},\mu \mid 2^{-U}) \geq \prod_{i = 1}^{m} a_{i}. \end{displaymath} 
This completes the proof of Proposition \ref{prop6}. \end{proof} 

\subsection{Splitting function}\label{s:splittingFunctionAnalysis} The \emph{branching function}, introduced by Shmerkin \cite{MR4634691}, has proved to be a valuable tool in studying the geometry of uniform sets, in the sense of Definition \ref{def:uniformSets}. We now introduce a counterpart of the branching function for splitting uniform sets:

\begin{definition}[Splitting function]\label{def:splittingFunction} Let $\ell,m,T,U \in \N$ with $U = \ell T$. Let $P \in \mathcal{S}(m,U)$ with splitting numbers $\{B_{i}\}_{i = 1}^{m}$. We define the \emph{splitting function} $f \colon [0,m] \to [0,m]$ by setting $f(0) = 0$, and
\begin{displaymath} f(k) := \frac{1}{\ell} \sum_{i = 1}^{k} B_{i}, \qquad k \in \{1,\ldots,m\}, \end{displaymath}
and then interpolating linearly.  \end{definition} 

\begin{notation} The numbers "$m$" and "$n$" below will generally have the relation $n = \ell m$. The reader should think that $\delta = 2^{-nT}$ is the "smallest interesting scale", and since $U = \ell T$, the same scale can also be expressed as $\delta = 2^{-mU}$.  \end{notation} 

Here is how the local splitting numbers $B_{i}$ are related to the global number $\|P\|_{\delta}$:
\begin{lemma}\label{lemma1} Let $\ell,m,T,U \in \N$ with $U = \ell T$. Let $P \in \mathcal{SU}(m,U)$. Then 
\begin{displaymath} - k \log_{2}(\ell + 1) - 1 \leq \|P\|_{2^{-k U}} -  \sum_{i = 1}^{k} B_{i} \leq k + \ceil{\log_{2}(1 + k \ell)}, \qquad 1 \leq k \leq m. \end{displaymath}
The left hand side is the splitting number from Definition \ref{def:splittingScales}. \end{lemma}
\begin{proof} Write $\delta := 2^{-mU}$, and fix $1 \leq k \leq m$. Write also $\Delta := 2^{-k U} = 2^{-k \ell T}$. Let $\mu$ be the uniform measure on $\cup \mathcal{D}_{\delta}(P)$. Now $\|P\|_{\Delta} = \|\mu\|_{\Delta}$, using the assumption $P \in \mathcal{U}(m,U)$ to ensure that $\mu$ assigns equal masses to cubes in $\mathcal{D}_{\Delta}(P)$. The plan is to apply Proposition \ref{prop6}, and to do so we need to compare $\|\mu\|_{\Delta}$ with $\|\mu\|_{\Delta}^{w}$. The relevant comparisons are given by Lemma \ref{lemma2} and \eqref{form26} (applied at scale $\Delta = 2^{-k \ell T}$):
\begin{align} -\log_{2} \mathcal{E}(\mu \mid \Delta) - 1 & \stackrel{\eqref{form26}}{\leq}  \|\mu\|_{\Delta}^{w} \leq \|\mu\|_{\Delta} \leq \|\mu\|_{\Delta}^{w} + \ceil{\log_{2}(1 + k \ell)} \notag\\
&\label{form27}\stackrel{\eqref{form26}}{\leq} -\log_{2} \mathcal{E}(\mu \mid \Delta) + \ceil{\log_{2}(1 + k \ell)}. \end{align} 
Next, note that $\mu$ is $\{2^{-jU}\}_{j = 1}^{k}$-splitting uniform with splitting numbers $\{B_{i}\}_{i = 1}^{k}$. This means by definition that $\|\mu^{Q}\|_{2^{-U}} = B_{i}$ for all $Q \in \mathcal{D}_{2^{-(i - 1)U}}(\mu)$ and all $1 \leq i \leq k$. By \eqref{form26}, this yields
\begin{displaymath} -\log_{2} \mathcal{E}_{\infty}(\mu^{Q} \mid 2^{-U}) \in [B_{i},B_{i} + 1], \qquad Q \in \mathcal{D}_{2^{-(i - 1)U}}(\mu), \, 1 \leq i \leq k, \end{displaymath} 
and Lemma \ref{lemma2} yields corresponding bounds for $\mathcal{E}(\mu^{Q} \mid 2^{-U})$:
\begin{displaymath} -\log_{2} \mathcal{E}(\mu^{Q} \mid 2^{-U}) \in [B_{i} - \log_{2}(\ell + 1),B_{i} + 1], \qquad Q \in \mathcal{D}_{2^{-(i - 1)U}}(\mu)\, 1 \leq i \leq k. \end{displaymath} 
We may now apply Proposition \ref{prop6} with $a_{i} = 2^{-B_{i} - 1}$ and $b_{i} = (\ell + 1)2^{-B_{i}}$ to deduce
\begin{displaymath} \sum_{i = 1}^{k} B_{i} - k \log_{2}(\ell + 1) \leq -\log_{2} \mathcal{E}(\mu \mid \Delta) \leq \sum_{i = 1}^{k} B_{i} + k. \end{displaymath}
Plugging these estimates back into \eqref{form27} completes the proof of Lemma \ref{lemma1}. \end{proof}

\subsection{Splitting function characterisations} We now use Lemma \ref{lemma1} to characterise $s$-splitting, $s$-splitting regular sets, and all scales $s$-splitting sets in terms of the behaviour of their splitting function. We first introduce some further terminology (some of it taken from \cite[Section 4.2]{MR4634691}):

\begin{definition}[$s$-linear, $s$-superlinear, and $s$-convex functions]\label{def:epsilonSuperlinear} Let $a < b$, $f \colon [a,b] \to \R$ and $\epsilon,s \geq 0$. We say that $f$ is \emph{$(s,\epsilon)$-superlinear on $[a,b]$} if
\begin{displaymath} f(x) \geq f(a) + s(x - a) - \epsilon(b - a), \qquad x \in [a,b]. \end{displaymath}
If $s = s_{f}(a,b) := (f(b) - f(a))/(b - a)$, we simply say that $f$ is \emph{$\epsilon$-superlinear on $[a,b]$}. 

We say that $f$ is \emph{$(s,\epsilon)$-linear on $[a,b]$} if 
\begin{displaymath} |f(x) - f(a) - s(x - a)| \leq \epsilon(b - a), \quad x \in [a,b]. \end{displaymath}
If $s = s_{f}(a,b)$, we say that $f$ is \emph{$\epsilon$-linear on $[a,b]$}.

We say that $f$ is \emph{$(s,\epsilon)$-convex on $[a,b]$} if 
\begin{displaymath} f(y) - f(x) \geq s(y - x) - \epsilon(b - a), \quad a \leq x \leq y \leq b. \end{displaymath}
 \end{definition} 

Recall the notion of $s$-splitting sets and its variants from Section \ref{s:sSplitting}. We may now characterise all those properties of $P$ in terms of the splitting function, provided that $P \in \mathcal{SU}(m,U)$. Analogous characterisations of e.g. the $(\delta,s)$-Frostman set property of a uniform set $P$ in terms of its branching function are well-known, see \cite[Lemma 2.24]{MR5057673}.

\begin{proposition}\label{prop10} For every $\epsilon > 0$ there exist $\ell_{0} = \ell_{0}(\epsilon) \in \N$ and $m_{0} = m_{0}(\epsilon) \in \N$ such that the following holds for all $\ell \geq \ell_{0}$ and $m \geq m_{0}$. Fix $s \in [0,1]$, and write $n := \ell m$.

Let $T,U \in \N$ with $U = \ell T$. Let $P \in \mathcal{SU}(m,U)$ with splitting function $f \colon [0,m] \to [0,m]$.
\begin{itemize}
\item[\textup{(a)}] If $f$ is $(s,\epsilon)$-superlinear on $[0,m]$, then $P$ is $(2^{-n T},s,2^{-T},2\epsilon n)$-splitting.
\item[\textup{(b)}] If $P$ is $(2^{-nT},s,2^{-T},\epsilon n)$-splitting, then $f$ is $(s,2\epsilon)$-superlinear on $[0,m]$.
\item[\textup{(c)}] If $f$ is $(s,\epsilon)$-linear on $[0,m]$, then $P$ is $(2^{-nT},s,2^{-T},2\epsilon n)$-splitting regular.
\item[\textup{(d)}] If $P$ is $(2^{-nT},s,2^{-T},\epsilon n)$-splitting regular, then $f$ is $(s,2\epsilon)$-linear on $[0,m]$.
\item[\textup{(e)}] If $f$ is $(s,\epsilon)$-convex on $[0,m]$, then $P$ is all scales $(2^{-nT},s,2^{-T},2\epsilon n)$-splitting.
\item[\textup{(f)}] If $P$ is all scales $(2^{-nT},s,2^{-T},\epsilon n)$-splitting, then $f$ is $(s,2\epsilon)$-convex on $[0,m]$.
\end{itemize}
\end{proposition}

\begin{proof} (a) In this part, we need $\ell_{0},m_{0} \in \N$ to be so large that
\begin{displaymath} m\log_{2}(\ell + 1) + 1 + \ell \leq \epsilon \ell m, \qquad \ell \geq \ell_{0}, \, m \geq m_{0}. \end{displaymath}
Write $n := \ell m$, $\delta := 2^{-nT}$, and let $\mu$ be the uniform measure on $\cup \mathcal{D}_{\delta}(P)$. With these choices, we claim that
\begin{equation}\label{form28} \|\mu\|_{2^{-hT}} \geq sh - (2\epsilon)\ell m , \qquad h \in \{0,\ldots,n\}. \end{equation} 
To deduce \eqref{form28}, first consider $h = k\ell$ with $1 \leq k \leq m$, so that $2^{-hT} = 2^{-kU}$. For such indices we may apply Lemma \ref{lemma1}, and the assumption in (a), to deduce
\begin{displaymath} \|\mu\|_{2^{-hT}} \geq \ell f(k) - k \log_{2}(\ell + 1) - 1 \geq s k \ell - k \log_{2}(\ell + 1) - 1 - \epsilon n. \end{displaymath} 
For general $h \in \{0,\ldots,\ell m\}$, first choose $k \in \{0,\ldots,m\}$ and $r \in \{0,\ldots,\ell - 1\}$ such that $h = k \ell + r$. Then, apply the previous special case and Proposition \ref{prop9} to deduce
\begin{align*} \|\mu\|_{2^{-hT}} \geq \|\mu\|_{2^{-k \ell T}} & \geq s k \ell - k \log_{2}(\ell + 1) - 1 - \epsilon n\\
& \geq s h - m \log_{2}(\ell + 1) - 1 - \ell - \epsilon n\\
& \geq sh - (2\epsilon)n. \end{align*} 
This yields part (a).

(b) In this part, we need to choose $\ell_{0} \in \N$ so large that 
\begin{displaymath} m/\ell + \ceil{\log_{2}(1 + m\ell)}/\ell \leq \epsilon m, \qquad \ell \geq \ell_{0}, \, m \geq 1.  \end{displaymath}
Fix $k \in \{1,\ldots,m\}$, and apply the second inequality in Lemma \ref{lemma1} to deduce
\begin{align*} f(k) = \tfrac{1}{\ell} \sum_{i = 1}^{k} B_{i} & \geq \tfrac{1}{\ell} \left(\|P\|_{2^{-k \ell T}} - k - \ceil{\log_{2}(1 + k\ell)} \right)\\
& \geq sk - (k/\ell) - \ceil{\log_{2}(1 + k\ell)}/\ell - \epsilon m \geq sk - 2\epsilon m.\\
& \end{align*} 
We omit the proofs of (c)-(d), as they are so similar to (a)-(b). One just needs to use Proposition \ref{prop9} and the upper bound for $\|P\|_{2^{-k\ell T}} \leq sk \ell + \epsilon n$.

We move to part (e). We need $\ell,m$ to be so large that
\begin{equation}\label{form31} m \log_{2}(\ell + 1) + 1 + 2\ell \leq \epsilon \ell m. \end{equation}
Recalling Definition \ref{def:allScales}, we need to fix $\Delta = 2^{-lT}$, $l \in \{0,\ldots,n\}$, and to show that $\mu^{Q}$ is $(\delta/\Delta,s,2^{-T},2\epsilon n)$-splitting for each $Q \in \mathcal{D}_{\Delta}(\mu) = \mathcal{D}_{\Delta}(P)$. We first consider the special case $l = k\ell$ for some $k \in \{0,\ldots,m\}$; in this case $P^{Q} := S_{Q}(P \cap Q) \in \mathcal{SU}(m - k,U)$, so Lemma \ref{lemma1} will be available.

We want to show that
\begin{equation}\label{form29} \|\mu^{Q}\|_{2^{-hT}} \geq sh - 2\epsilon n, \qquad h \in \{0,\ldots,n - l\}. \end{equation}
To this end, note that the splitting numbers $\{B^{Q}_{i}\}_{i = 1}^{m - k}$ of $P^{Q}$ are related to the splitting numbers $\{B_{i}\}_{i = 1}^{m}$ of $P$ by the formula $B^{Q}_{i} = B_{i + k}$, $i \in \{1,\ldots,m - k\}$. By Lemma \ref{lemma1}, for $r \in \{1,\ldots,m - k\}$, it holds
\begin{equation}\label{form32} \|\mu^{Q}\|_{2^{-rU}} = \|P^{Q}\|_{2^{-rU}} \geq \sum_{i = 1}^{r} B^{Q}_{i} - m\log_{2}(\ell + 1) - 1 = \sum_{i = k + 1}^{k + r} B_{i} - m\log_{2}(\ell + 1) - 1.  \end{equation} 
Now, the $(s,\epsilon)$-convexity of $f$ is equivalent to
\begin{displaymath} \sum_{i = a + 1}^{b} B_{i} \geq \ell (b - a) s - \epsilon n, \qquad 0 \leq a \leq b \leq m, \, a,b \in \N \cup \{0\}. \end{displaymath}
Therefore, \eqref{form32} implies
\begin{equation}\label{form30} \|\mu^{Q}\|_{2^{-r \ell T}} \geq \ell rs - m \log_{2}(\ell + 1) - 1 - \epsilon n, \qquad r \in \{0,\ldots,m - k\}. \end{equation}
To prove \eqref{form29}, fix $h \in \{0,\ldots,n - l\}$, then choose $r \in \{0,\ldots,m - k\}$ and $t \in \{0,\ldots,\ell - 1\}$ such that $h = r\ell + t$. Now we may deduce from \eqref{form30} and Proposition \ref{prop9} that
\begin{align} \|\mu^{Q}\|_{2^{-hT}} \geq \|\mu^{Q}\|_{2^{-r \ell T}} & \geq \ell r s - m \log_{2}(\ell + 1) - 1 - \epsilon n \notag\\
&\label{form33} \geq sh - m \log_{2}(\ell + 1) - 1 - \ell - \epsilon n.  \end{align}
This estimate will be good enough to prove the general case, where $l \in \{0,\ldots,n\}$ is arbitrary. Indeed, write $l = k \ell - r$ for some $k \in \{0,\ldots,m\}$ and $r \in \{0,\ldots,\ell - 1\}$. Let $Q \in \mathcal{D}_{2^{-l T}}(\mu)$. Note that $\mu^{Q}$ can be written as convex combination of the measures 
\begin{displaymath} \nu_{Q'} = \frac{\mu(Q)}{\mu(Q')}\mu^{Q}|_{S_{Q}(Q')}, \qquad Q' \in \mathcal{D}_{2^{-k \ell T}}(P \cap Q). \end{displaymath} 
Therefore, Proposition \ref{prop13} implies
\begin{equation}\label{form35} \|\mu^{Q}\|_{2^{-hT}} \geq \min_{Q' \in \mathcal{D}_{2^{-k\ell T}}(P \cap Q)} \|\nu_{Q'}\|_{2^{-hT}}, \qquad h \in \{0,\ldots,n - l\}. \end{equation} 
Finally, it is easy to check that $\|\nu_{Q'}\|_{2^{-hT}} = \|\mu^{Q'}\|_{2^{-(h - r)T}}$ for $h \geq r$, and in particular for $h \geq \ell$. Now $Q' \in \mathcal{D}_{2^{-k\ell T}}(P)$, so using \eqref{form33}, and $r \leq \ell$,
\begin{displaymath} \|\mu^{Q'}\|_{2^{-(h - r)T}} \geq s(h - r) - m \log_{2}(\ell + 1) - 1 - \ell - \epsilon n \stackrel{\eqref{form31}}{\geq} sh - 2\epsilon n, \quad h \geq \ell. \end{displaymath}
Combine this estimate with \eqref{form35} to complete the proof of \eqref{form29} -- and hence (e) -- for $h \geq \ell$. For $h < \ell$, we may use the trivial estimate $\|\mu^{Q}\|_{2^{-hT}} \geq 0 \geq sh - 2\epsilon n$. The final inequality is true by for $h < \ell$ by \eqref{form31}, and since $s \leq 1$.

We turn to the proof of (f). We will need $\ell,m$ to be so large that
\begin{displaymath} m + \ceil{\log_{2}(1 + \ell m)} \leq \epsilon \ell m = \epsilon n. \end{displaymath}
We assume that $P$ is all scales $(2^{-nT},s,2^{-T},\epsilon n)$-splitting, and the goal is to show that
\begin{equation}\label{form37} \sum_{i = k + 1}^{k + r} B_{i} = \ell(f(k + r) - f(k)) \geq \ell r s - 2\epsilon n, \qquad 0 \leq k < k + r \leq m. \end{equation} 
Fix $Q \in \mathcal{D}_{2^{-k\ell T}}(P)$, and note (again) that $P^{Q} = S_{Q}(P \cap Q) \in \mathcal{SU}(m - k,U)$, and the splitting numbers of $P^{Q}$ are given by $B_{i}^{Q} = B_{i + k}$, for $i \in \{1,\ldots,m - k\}$. Therefore, using Lemma \ref{lemma1},
\begin{equation}\label{form36} \sum_{i = k + 1}^{k + r} B_{i} = \sum_{i = 1}^{r} B_{i}^{Q} \geq \|P^{Q}\|_{2^{-rU}} - m - \ceil{\log_{2}(1 + \ell m)}. \end{equation} 
Now recall that $U = \ell T$, and use the all scales $(2^{-nT},s,2^{-T},\epsilon n)$-splitting property of $P$ to deduce $\|P^{Q}\|_{2^{-rU}} = \|P^{Q}\|_{2^{-\ell r T}} \geq \ell r s - \epsilon n$. Combining this lower bound with \eqref{form36} verifies \eqref{form37}, and completes the proof of (f). \end{proof}


 
 
As a corollary of Proposition \ref{prop10}, we deduce that $s$-splitting regularity implies all scales $s$-splitting in the class $\mathcal{SU}(m,U)$:
 
 \begin{cor}\label{cor1} For every $\epsilon > 0$ there exist $\ell_{0} = \ell_{0}(\epsilon) \in \N$ and $m_{0} = m_{0}(\epsilon) \in \N$ such that the following holds for all $\ell \geq \ell_{0}$ and $m \geq m_{0}$. Fix $s \in [0,1]$, and write $n := \ell m$.
 
  Let $\ell,m,T,U \in \N$ with $U = \ell T$, write $\delta := 2^{-nT}$, and let $P \in \mathcal{SU}(m,U)$ be a $(\delta,s,2^{-T},\epsilon n)$-splitting regular set. Then $P$ is all scales $(\delta,s,2^{-T},8\epsilon n)$-splitting.
 \end{cor}

\begin{proof} Assume that $\ell,m$ are so large that Proposition \ref{prop10}(d)-(e) hold (with constants $\epsilon$ and $4\epsilon$, respectively). Then the splitting function $f \colon [0,m] \to [0,m]$ is $(s,2\epsilon)$-linear by Proposition \ref{prop10}(d), and consequently
\begin{displaymath} f(y) - f(x) \geq (sy - 2\epsilon m) - (sx + 2\epsilon m) = s(y - x) - 4\epsilon m, \quad 0 \leq x \leq y \leq m.  \end{displaymath}
Therefore $f$ is $(s,4\epsilon)$-convex, which implies by Proposition \ref{prop10}(e) that $P$ is all scales $(2^{-nT},s,2^{-T},8\epsilon n)$-splitting. \end{proof} 
 

\bibliographystyle{plain}
\bibliography{references}

\end{document}